\documentclass[a4paper,11pt]{article}
\usepackage{aligned-overset}
\usepackage{amsmath,amsthm}
\usepackage{authblk}
\usepackage[style=numeric-comp,maxbibnames=99,bibencoding=utf8,giveninits=true,backend=biber]{biblatex}
\usepackage{booktabs}
\usepackage{cancel}
\usepackage{cases}
\usepackage{colortbl}
\usepackage[hmargin={26mm,26mm},vmargin={30mm,35mm}]{geometry}
\usepackage{nicefrac}
\usepackage{newclude} 
\usepackage[colorlinks,allcolors={blue}]{hyperref}
\usepackage{paralist}
\usepackage{subcaption}
\usepackage{enumitem}
\usepackage[compact,small]{titlesec}
\usepackage{tikz-cd}
\usetikzlibrary{arrows,arrows.meta,calc,positioning,shapes.geometric}
\usepackage{xcolor}
\usepackage{dsfont}
\usepackage{graphicx}
\usepackage{float}
\usepackage{algorithm}
\usepackage{algpseudocode}

\usepackage{newtxtext}
\usepackage{newtxmath}

\newcommand{\email}[1]{\href{mailto:#1}{#1}}

\numberwithin{equation}{section}

\titleformat{\paragraph}[hang]{\normalfont\normalsize\itshape}{\theparagraph}{1em}{}
\titlespacing*{\paragraph}{0pt}{2ex plus .5ex minus .2ex}{1ex plus .2ex}
\titleformat{\subparagraph}[runin]{\normalfont\normalsize\bfseries}{}{0pt}{}
\titlespacing*{\subparagraph}{0pt}{1.5ex plus .5ex minus .2ex}{1em}

\newtheorem{theorem}{Theorem}

\theoremstyle{remark}
\newtheorem{remark}[theorem]{Remark}
\theoremstyle{definition}

\newcommand{\Real}{\mathbb{R}}

\DeclareMathOperator{\GRAD}{\nabla}

\DeclareMathOperator{\DIV}{\nabla \cdot}

\usepackage[normalem]{ulem}
\newcounter{corr}
\definecolor{violet}{rgb}{0.580,0.,0.827}
\newcommand{\corr}[3]{\typeout{Warning : a correction remains in page \thepage}
 \stepcounter{corr}
	      {\color{blue}\ifmmode\text{\,\sout{\ensuremath{#1}}\,}\else\sout{#1}\fi}
             {\color{red}#2}
             {\color{violet} #3}
}

\usepackage{marginnote}

\usepackage{pgfplots,pgfplotstable}
\pgfplotsset{compat=1.18}
\usepackage{tikz-cd}

\graphicspath{{figures/}}

\newcommand{\DR}{\textcolor{orange}} 
\newcommand{\comment}[1]{} 

\begin{document}

\title{A solution strategy for multiple simulations in data inversion: application to electrical resistivity tomography}

\author[1]{Baptiste Cellier-Valencia}
\author[1,2]{J\'er\^ome Droniou}
\author[3]{Delphine Roubinet}
\affil[1]{IMAG, CNRS, Montpellier, France, \email{baptiste.cellier@umontpellier.fr},\email{jerome.droniou@cnrs.fr}}
\affil[2]{School of Mathematics, Monash University, Melbourne, Australia}
\affil[3]{Geosciences Montpellier, University of Montpellier, CNRS, Montpellier, France. \email{delphine.roubinet@umontpellier.fr}}
\maketitle

\begin{abstract}
In this paper, we design and test a new solution strategy for describing a fracture network in a rock medium, based on the inversion of Electrical Resistivity Tomography (ERT) measurements. ERT surveys provide large amounts of data, whose inversion requires numerous forward simulations and can therefore lead to a significant computational cost. In the inversion procedure considered here, the forward model is a 2.5D discrete-dual-porosity model formulated in the Fourier domain and each candidate fracture network requires the solution of one linear system per current-injection source and per Fourier wavenumber. To reduce the computational cost, we propose a static condensation method that exploits the following fact: the electrical source only impacts a few well-localised coefficients in the system's matrix. For each wavenumber, an important part of the system's matrix can be factorized and stored. Each source then only requires the solution of a small dense system. On a realistic test case, the method is up to three times faster than the full method that consists in solving the complete system for each source and wavenumber, at the price of a higher memory usage, and its benefit grows with the grid resolution and the number of sources.\medskip\\
  \textbf{Key words:} electrical resistivity tomography, discrete fracture network,
  static condensation, Schur complement, 2.5D modelling, inversion of geophysical data
  \medskip

\end{abstract}

\section{Introduction}

Electrical resistivity tomography (ERT) is a promising geophysical technique to determine the location, orientation and density of fractures in rock~\cite[e.g.,][]{Boadu2005,Beskardes2018,Demirel2018}. During this field experiment, an electric current is injected into the ground through a first pair of electrodes (placed at the surface or in boreholes), and the resulting potential difference is measured by a second pair. Repeated over a large number of electrode configurations (quadrupoles), these measurements are sensitive to the conductivity contrast between fractures and the surrounding rock matrix.

Recovering the fracture network from ERT data is a nonlinear and ill-posed inverse problem, since different fracture geometries may produce nearly identical apparent resistivity data. While many methods are usually employed to adress this challenge in the context of equivalent porous media without the presence of fractures~\cite[e.g.,][]{Galetti2018,Wagner_2021,Johnson_2022}, we focus here on a method recently developed for fractured rocks~\cite{Lelimouzin2024}. Its computational cost is very significative: each candidate network requires a complete forward simulation. A forward simulation consists on one forward problem per electrode, in which that electrode acts as a point current source. Since Poisson's equation is linear with respect to its source term, the potential generated by any pair of electrodes is then obtained by superposition of these solutions. The cost of the forward solver is thus the limiting factor of the whole inversion method because of the hight number of electrodes $N_s$, and it directly determines the number of realizations that can be explored.
In this work, the forward problem is described by the 2.5D discrete-dual-porosity formulation (DDP-2.5D)~\cite{Caballero2017}, in which a Fourier transform is applied to the Poisson's equation that governs the electrical potential in a 3D domain. The forward problem is transformed in a family of 2D problems indexed by a wavenumber in which fractures are represented explicitly as one-dimensional elements embedded in a coarser finite-volume discretization of the rock matrix~\cite{Roubinet2014}. The fracture--matrix current exchange is treated analytically at the scale of each fracture. The DDP-2.5D formulation is used to reduce the computational cost of the simulations. It permites, for a given electrode, to solve a small number $N_\omega$ of independent two-dimensional problems, one per wavenumber,  combined through an optimized quadrature~\cite{Xu2000} instead of a costly three-dimensional problem. To imitate an infinite medium on a bounded computational domain, mixed (Robin) boundary conditions are imposed on the lateral and bottom boundaries~\cite{DeyMorrison1979}. Their coefficients depend explicitly on the distance between each boundary point and the current source. Consequently, unlike in many classical problems where moving the source only modifies the right-hand side of the linear system, here the system matrix itself changes from one source to another. A straightforward implementation must assemble and factorize $N_\omega \times N_s$ sparse matrices (typically $N_\omega = 4$ and $N_s = 128$, i.e.,\ $512$ factorizations per candidate network).

To solve efficiently this large number of linear systems, we propose to use a static condensation method (SCM). Static condensation was introduced to eliminate a subset of the degrees of freedom of a linear system before solving it. It is now a standard ingredient of hybrid discretization methods, such as the Hybrid High-Order method, in which the unknowns attached to the mesh elements are \emph{locally} eliminated, so that only these face unknowns are globally coupled in the global system~\cite{DiPietroDroniou2020}. The main strategy of our approach is to use static condensation on a\emph{ global level}, by exploiting the structure of the system and of the inversion problem.

At a fixed wavenumber, the unknowns are split into a set of internal unknowns, whose equations do not depend on the source position, and a set of external unknowns carrying the source-dependent boundary conditions. The internal block is factorized once per wavenumber, and the Schur complement onto the external unknowns is precomputed for all sources. For each source, only a diagonal update of this dense, symmetric positive definite condensed matrix and its solution are then required. The method is exact, in the sense that it introduces no approximation with respect to the original discretization, and it requires no modification of the physical model.

The remainder of the paper is organized as follows. Section~\ref{sec:methods} presents the methods, including the considered inversion method (Section~\ref{sec:geophysical-strategy}), the forward 2.5D DDP model (Section~\ref{sec:Model}), its numerical formulation (Section~\ref{sec:discretization}),and the static condensation strategy and algorithm (Section~\ref{sec:static-condensation}). Section~\ref{sec:numerical-results} reports numerical results and illustrates the performance and the limits of the proposed method, including its gain in an inversion framework. Conclusions and perspectives are provided in Section~\ref{sec:conclusion}, while an appendix is provided to provide the precise formulae of certain coefficients used in the model and its discretisation.

\section{Methods}\label{sec:methods}
\subsection{Geophysical inversion algorithm}\label{sec:geophysical-strategy}

This work is motivated by the inversion of ERT data in fractured media proposed in~\cite{Lelimouzin2025}. This inversion is applied to the cross-borehole ERT data of the Farum site (Denmark), a contaminated aquifer in which a remediation reagent was injected and its spreading monitored by time-lapse cross-borehole electrical tomography~\cite{Levy2022}. The injection created narrow conductive pathways, which can be represented as fractures~\cite{Lelimouzin2024}. As in any ERT survey, the data consist of a large number of measurements: the current is injected successively at a large number of source positions along the boreholes and, for each source, the potential difference is measured between many pairs of electrodes. These multiple measurements enable one to compute the apparent resistivity of the medium, which is a function of the conductivity and the geometry of the fractures. A candidate network is evaluated for its ability to fit the data by a misfit function. The inversion aims at finding a fracture network that minimizes this misfit function. 

\begin{figure}[H]
\centering
\begin{tikzpicture}[x=0.0625\linewidth, y=0.0625\linewidth, font=\footnotesize,
    box/.style={draw=black!70, fill=white, rounded corners=2pt, align=center, inner sep=3pt, line width=0.5pt},
    fwd/.style={box, draw=red!75!black, fill=red!8, line width=1.1pt},
    test/.style={draw=black!70, fill=white, diamond, aspect=2, align=center, inner sep=1pt, line width=0.5pt},
    flow/.style={-{Stealth[length=5pt]}, line width=0.7pt, black!75},
    joinline/.style={line width=0.7pt, black!75},
    band/.style={font=\footnotesize\bfseries, rotate=90}]
\fill[blue!15]   (0,0)    rectangle (16,-2.3);  \fill[blue!40]   (0,0)    rectangle (0.6,-2.3);
\fill[orange!18] (0,-2.5) rectangle (16,-6.5);  \fill[orange!50] (0,-2.5) rectangle (0.6,-6.5);
\fill[green!18]  (0,-6.7) rectangle (16,-10.2); \fill[green!45]  (0,-6.7) rectangle (0.6,-10.2);
\node[band] at (0.3,-1.15) {Initialization};
\node[band] at (0.3,-4.5)  {Update};
\node[band] at (0.3,-8.45) {Evaluate};
\node[font=\scriptsize\bfseries, text=blue!60!black] (start) at (15.2,-1.15) {START};
\node[box] (init) at (12.6,-1.15) {Model\\without fracture};
\node[fwd] (fwd0) at (8.4,-1.15) {Forward\\model};
\node[box] (lik0) at (3.0,-1.15) {Misfit};
\draw[flow] (start) -- (init);
\draw[flow] (init) -- (fwd0);
\draw[flow] (fwd0) -- (lik0);
\draw[box] (1.2,-2.8) rectangle (15.4,-6.2);
\node[anchor=west] at (3.6,-3.15) {Optimization of the position and length of the new fracture (direct search)};
\node[box]  (add)  at (3.0,-4.2)  {Add a new\\fracture};
\node[fwd]  (fwd1) at (6.6,-4.2)  {Forward\\model};
\node[box]  (lik1) at (9.4,-4.2)  {Misfit};
\node[test] (conv) at (12.4,-4.2) {Convergence\\or max reached?};
\node[box]  (upd)  at (9.4,-5.5)  {Update position and length};
\draw[flow] (lik0.south) -- (add.north);
\draw[flow] (add) -- (fwd1);
\draw[flow] (fwd1) -- (lik1);
\draw[flow] (lik1) -- (conv);
\draw[flow] (conv.south) |- (upd.east) node[pos=0.25, right, font=\scriptsize] {no};
\draw[flow] (upd.west) -| (fwd1.south);
\node[test] (acc)  at (11.8,-8.25) {Misfit\\decreased?};
\node[box]  (yes)  at (7.6,-7.2)  {Keep the fracture};
\node[box]  (no)   at (7.6,-9.3)  {Discard the fracture};
\node[test] (stop) at (2.6,-8.25) {10 successive\\rejects?};
\node[font=\scriptsize\bfseries, text=orange!70!black] (end) at (2.6,-9.75) {END};
\coordinate (merge) at (4.6,-8.25);
\draw[flow] (conv.east) -- (14.6,-4.2) node[pos=0.5, above, font=\scriptsize] {yes} |- (acc.east);
\draw[flow] (acc.north) |- (yes.east) node[pos=0.25, right, font=\scriptsize] {yes};
\draw[flow] (acc.south) |- (no.east) node[pos=0.25, right, font=\scriptsize] {no};
\draw[joinline] (yes.west) -| (merge);
\draw[joinline] (no.west) -| (merge);
\draw[flow] (merge) -- (stop.east);
\draw[flow] (stop.south) -- (end) node[pos=0.4, right, font=\scriptsize] {yes};
\draw[flow] (stop.west) -- (0.85,-8.25) |- (add.west) node[pos=0.1, right, font=\scriptsize] {no};
\end{tikzpicture}
\caption{Workflow of the discrete inversion. At each iteration, a new fracture is added and its position and length are optimized by a direct search, the previous fractures being kept fixed. The fracture is kept only if it decreases the misfit. The forward model (red boxes) is the most expensive step.\label{fig:ddp_inversion}}
\end{figure}
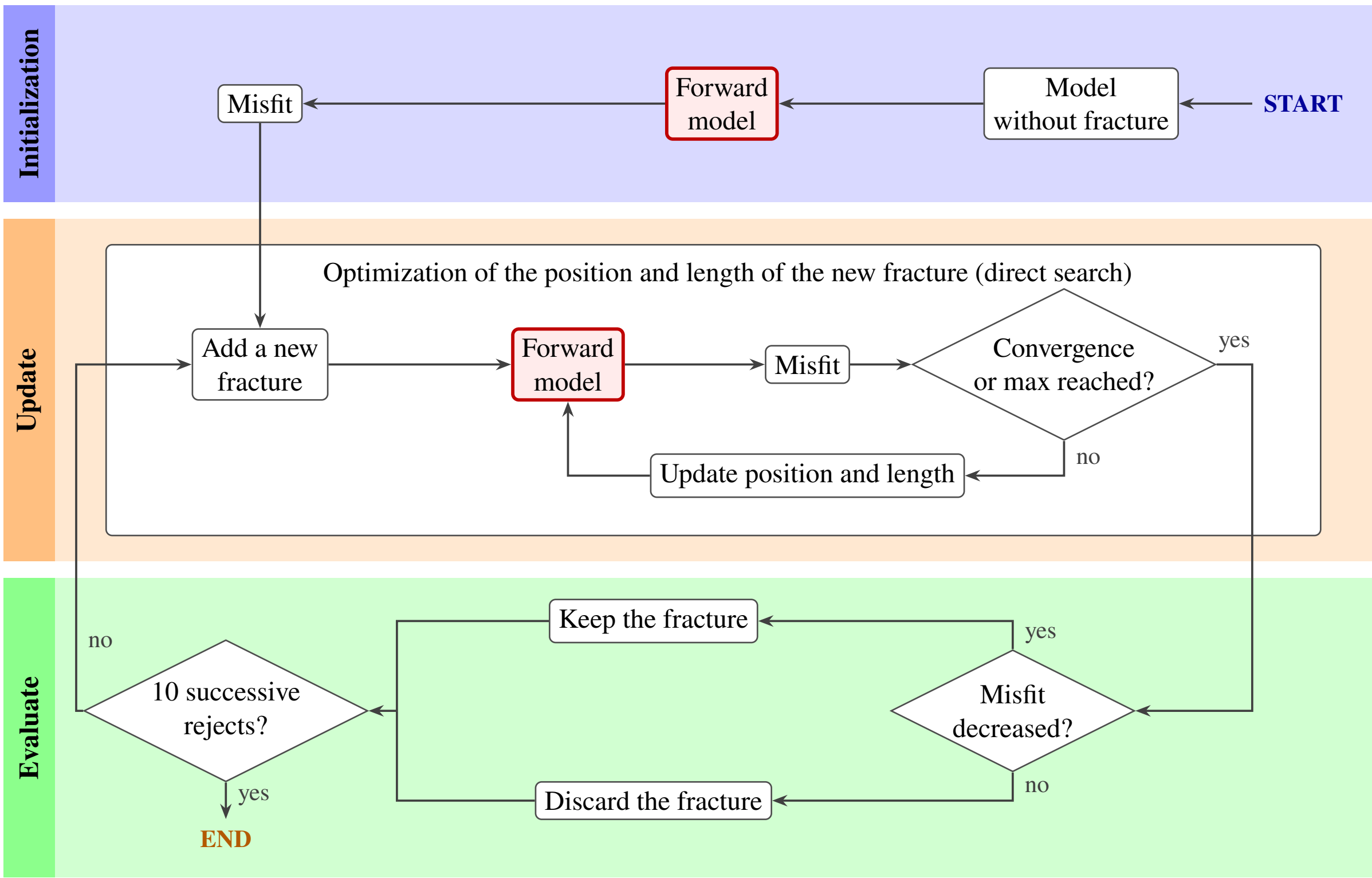

The inversion algorithm developed in~\cite{Lelimouzin2024} builds a fracture network step by step (Figure~\ref{fig:ddp_inversion}). The aperture and conductivity are constant, and each fracture is described by its position and length $(x,y,l)$ (all the fractures are considered horizontal). The algorithm starts with an empty network and adds fractures one by one. At each step, the triple $(x_0,y_0,l_0)$ of the new fracture is considered as a current solution, while the previous fractures are kept fixed. Starting from a random guess, the misfit is evaluated at trial points around the current solution. If a trial point decreases the misfit, it becomes the new solution; otherwise, the trial points are moved closer. The search stops when this distance is below a tolerance or after a maximum number of evaluations. The result is only a local minimum, so different initial guesses may give different fractures. Finally, the new fracture is kept only if it decreases the global misfit. The algorithms stops for 10 successive rejects of new fractures.

The principal limitation of this algorithm is that each fracture fixed can not be modified later, and an important misfit can be blocked close to a local minimum. Other algorithms have been proposed to adress this limitation, for example the reversible jump Monte Carlo Markov Chain (RJ-MCMC) algorithm, presented in~\cite{Lelimouzin2025}. Adapting our approach to this algorithm is the purpose of an ongoing work.

\begin{remark}
    The algorithm presented here only considers horizontal fractures, but it can be extended to fractures with arbitrary orientations. In this case, the fracture is described by its center $(x,y)$, its length $l$, and its orientation $\theta$. The direct search algorithm can be applied in the same way, but the search space is now four-dimensional instead of three-dimensional. For this purpose, the forward model presented in Section~\ref{sec:Model} must accept fractures with arbitrary orientations.
\end{remark}


\subsection{Forward model}\label{sec:Model}

This section presents the continuous model: the reduction of the three-dimensional problem to a family of two-dimensional problems (Section~\ref{sec:model:2.5D}), and the equations satisfied by the electrical potential in the rock matrix and in the fracture network, together with the boundary conditions (Section~\ref{sec:model:continuous}). The discretization of this model is described in Section~\ref{sec:discretization}.

\subsubsection{From the three-dimensional problem to the 2.5D formulation}\label{sec:model:2.5D}

Let $D=\Real\times\Real\times(-\infty,0)$ be the subsurface, the ground surface being the plane $\{z=0\}$(for the purpose of the presentation of the reduction to 2.5D, we consider an unbounded domain). A current of intensity $I$ is injected by an electrode located at $(x_s,y_s,z_s)\in D$. The electrical potential $\phi$ is governed by the Poisson equation
\begin{equation}\label{eq:poisson-3d}
-\DIV{(\sigma\GRAD{\phi})}=I\,\delta_{(x_s,y_s,z_s)}(x,y,z)\qquad\text{in $D$},
\end{equation}
where $\sigma$ is the electrical conductivity of the medium and $\delta_{(x_s,y_s,z_s)}$ is the Dirac mass at the current injection point $(x_s,y_s,z_z)$. The ground surface is insulating, so that $\sigma\GRAD\phi\cdot\vec{n}=0$ on $\{z=0\}$, and $\phi$ vanishes at infinity.

Following \cite{Caballero2017}, we assume that:
\begin{itemize}[label=\textbullet]
  \item the medium is invariant in the $y$-direction: the conductivity does not depend on $y$, and the fractures are planes orthogonal to the $(x,z)$-plane, so that the projection of each fracture on this plane is a segment;
  \item without loss of generality, the source is located in the plane $\{y=0\}$, i.e., $y_s=0$.
\end{itemize}
Under these assumptions, $\phi$ is an even function of $y$, and it is natural to consider its Fourier-cosine transform in the $y$-direction:
\begin{equation}\label{eq:cosine-transform}
\tilde{\phi}(x,z,\omega)=\int_0^{+\infty}\phi(x,y,z)\cos(\omega y)\,dy,
\qquad
\phi(x,y,z)=\frac{2}{\pi}\int_0^{+\infty}\tilde{\phi}(x,z,\omega)\cos(\omega y)\,d\omega,
\end{equation}
where $\omega\ge 0$ is the wavenumber associated with $y$. Applying this transform to \eqref{eq:poisson-3d} shows that, for each wavenumber $\omega$, the transformed potential solves the two-dimensional problem
\begin{equation}\label{eq:poisson}
-\DIV{(\sigma\GRAD{\tilde\phi})}+\omega^2\sigma\tilde\phi=\frac{I}{2}\,\delta_{(x_s,z_s)}\qquad\text{in $\Real\times(-\infty,0)$}.
\end{equation}
The potential $\phi$ is then recovered by a numerical quadrature of the inverse transform in \eqref{eq:cosine-transform} over a finite set of wavenumbers. In the rest of the article, $\omega$ is fixed and the tilde is dropped: $\phi$ denotes the solution of \eqref{eq:poisson}.

\subsubsection{Continuous equations}\label{sec:model:continuous}

\begin{figure}[H]
\centering
\begin{tikzpicture}[x=0.15\textwidth, y=0.15\textwidth,
    gridblue/.style={draw={rgb,255:red,51;green,102;blue,255}},
    frac/.style={black, line width=0.8pt},
    fraclabel/.style={font=\footnotesize\itshape, inner sep=2pt}]
\draw[gridblue, line width=1.6pt] (0,0) rectangle (3,3);
\node at (2.4,0.5) {$\Omega_m$};
\node[above] at (1.5,3) {$\partial\Omega_N$};
\node[left] at (0,1.5) {$\partial\Omega_R$};
\node[right] at (3,1.5) {$\partial\Omega_R$};
\node[below] at (1.5,0) {$\partial\Omega_R$};
\coordinate (a1) at (0.37,2.32);
\coordinate (a6) at (1.40,0.72);
\coordinate (b1) at (0.45,1.61);
\coordinate (b4) at (1.66,1.74);
\coordinate (c1) at (1.66,2.83);
\coordinate (c3) at (2.41,2.57);
\coordinate (a3) at (intersection of a1--a6 and b1--b4);
\draw[frac] (a1) -- (a3) node[fraclabel, midway, above right] {1};
\draw[frac] (a3) -- (a6) node[fraclabel, midway, above right] {2};
\draw[frac] (b1) -- (a3) node[fraclabel, midway, below] {3};
\draw[frac] (a3) -- (b4) node[fraclabel, midway, above] {4};
\draw[frac] (c1) -- (c3) node[fraclabel, midway, above right] {5};
\end{tikzpicture}
\caption{Domain $\Omega$, rock matrix $\Omega_m$ and fracture network $\Omega_f$ made of $N=3$ geophysical fractures divided in $N_f=5$ fractures numbered in italics (modified from \cite{Roubinet2014}).}\label{fig:fracture-network}
\end{figure}
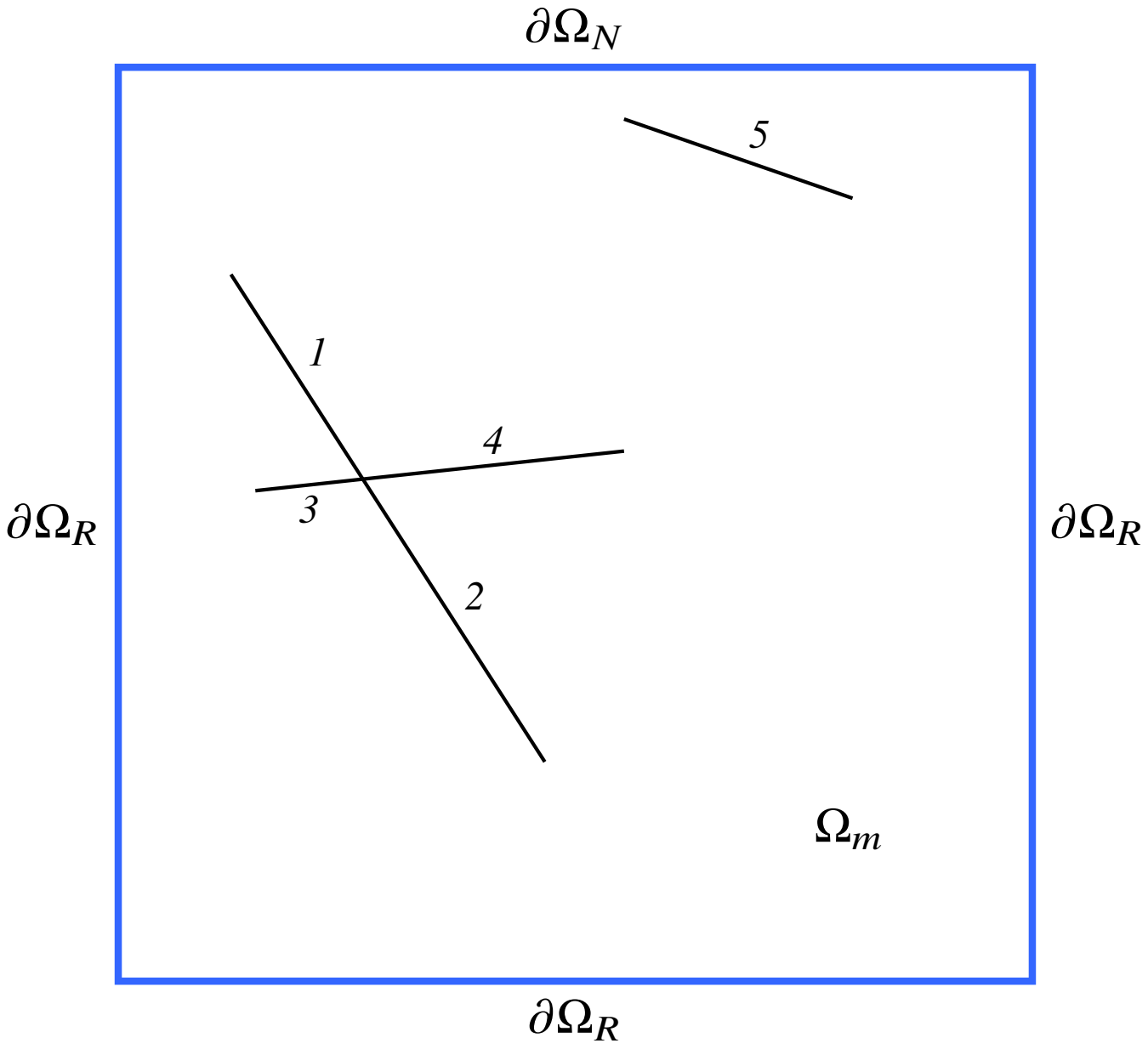

\subparagraph{Domains.}
Aiming at a numerical discretisation of the model, we consider now a bounded region.
The computational domain is the rectangle $\Omega=(0,L_x)\times(-L_z,0)$, whose boundary is split into the ground surface $\partial\Omega_N=(0,L_x)\times\{0\}$ (north side) and the remaining part $\partial\Omega_R=\partial\Omega\setminus\overline{\partial\Omega_N}$ (west, south and east sides), which artificially truncates the subsurface. This domain is decomposed as
\begin{equation*}
\Omega=\Omega_f\cup\Omega_m,
\end{equation*}
where $\Omega_f$ is the fracture network and $\Omega_m=\Omega\setminus\Omega_f$ is the rock matrix (Figure~\ref{fig:fracture-network}).

The fracture network is made of $N$ geophysical fractures. For a better representation of the model, the following convention is applied: a geophysical fracture is divided in several fracture segments so that two fracture segments can only intersect at their extremities. To simplify the discussion, a fracture segment is just called fracture. The fracture network contains $N_f$ fractures, indexed by $k\in\{1,\dots,N_f\}$: $\Omega_f=\bigcup_{k=1}^{N_f}f_k$. A fracture $f_k$ is characterized by:
\begin{itemize}[label=\textbullet]
  \item its two extremities $i_k$ and $j_k$,
  \item its length $L_k$,
  \item its aperture $e_f^k$ and its electrical conductivity $\sigma_f^k$,
  \item its coefficient of electrical exchange with the rock matrix $\alpha^k>0$,
  \item the abscissa $x_k\in[0,L_k]$ along the fracture, with $x_k=0$ at $i_k$ and $x_k=L_k$ at $j_k$.
\end{itemize}
The conductivity of the rock matrix is a given function $\sigma_m$ on $\Omega_m$. We assume that no source lie in a fracture.

\subparagraph{Equations in the rock matrix and in the fractures.}
The potential is described by the matrix potential $\phi_m$, defined on $\Omega$, and by the fracture potentials $\phi_f^k:[0,L_k]\to\Real$, $k\in\{1,\dots,N_f\}$. Since the aperture of the fractures is very small compared to the size of the domain, the fractures are modelled as one-dimensional objects \cite{Roubinet2014}. Along each fracture, the conservation of current, integrated over the aperture, gives
\begin{equation}\label{eq:fracture-ode}
-e_f^k\sigma_f^k\frac{d^2\phi_f^k}{dx_k^2}+\omega^2e_f^k\sigma_f^k\,\phi_f^k=\alpha^k\big(\phi_m-\phi_f^k\big)\qquad\text{in $(0,L_k)$},\quad k\in\{1,\dots,N_f\}.
\end{equation}
The right-hand side is the current exchanged by the fracture with the surrounding rock matrix, per unit length.

Equation~\eqref{eq:poisson} does not consider the fractures. To have a conservative model, the current exchanged by the rock matrix with the fractures must be added to \eqref{eq:poisson}. Considering $\sigma=\sigma_m$, we obtain the following equation: 
\begin{equation}\label{eq:matrix-pde}
-\DIV{(\sigma_m\GRAD{\phi_m})}+\omega^2\sigma_m\phi_m+\sum_{k=1}^{N_f}\alpha^k\big(\phi_m-\phi_f^k\big)\,\delta_{f_k}=\frac{I}{2}\,\delta_{(x_s,z_s)}\qquad\text{in $\Omega$},
\end{equation}
where $\delta_{f_k}$ is the one-dimensional Dirac measure supported on the fracture $f_k$.

The fractures are connected to each other at their common extremities, where the fracture potentials are continuous and the current is conserved.

\subparagraph{Boundary conditions.}
The ground surface is insulating, which gives the homogeneous Neumann condition
\begin{equation}\label{eq:neumann}
\sigma_m\GRAD\phi_m\cdot\vec{n}=0\qquad\text{on $\partial\Omega_N$},
\end{equation}
where $\vec{n}$ is the outward unit normal to $\Omega$. The other sides of $\Omega$ do not correspond to a physical boundary: they truncate a subsurface that is infinite in the $x$- and $z$-directions. Far from the source and from the fractures, the medium is assumed to be homogeneous, and the solution of \eqref{eq:poisson} then behaves like the solution in an infinite homogeneous medium, which is proportional to $K_0(\omega r)$ \cite{DeyMorrison1979}. Here, $K_0$ and $K_1$ (used below) are the modified Bessel functions of the second kind of orders $0$ and $1$, respectively, and $r=|\vec{r}|$ with $\vec{r}=(x-x_s,z-z_s)$ the vector from the source to the point $(x,z)$. The Robin condition
\begin{equation}\label{eq:robin}
\frac{\partial\phi_m}{\partial\vec{n}}+\Gamma_s\,\phi_m=0\qquad\text{on $\partial\Omega_R$},
\qquad\text{with}\quad
\Gamma_s(x,z)=\omega\,\frac{K_1(\omega r)}{K_0(\omega r)}\,\frac{\vec{r}\cdot\vec{n}}{r},
\end{equation}
is exactly satisfied by this asymptotic solution, and is therefore used to mimic the infinite extent of the subsurface \cite{DeyMorrison1979}. Note that the coefficient $\Gamma_s$ depends both on the wavenumber $\omega$ and, through $\vec{r}$, on the position $s$ of the source, which leads us to a key remark for our approach: \emph{apart from the source term, the Robin condition \eqref{eq:robin} is the only part of the model that depends on $s$}.

To summarize, the continuous model consists in finding the matrix potential $\phi_m$ and the fracture potentials $(\phi_f^k)_{1\le k\le N_f}$ satisfying the fracture equations \eqref{eq:fracture-ode}, the matrix equation \eqref{eq:matrix-pde}, the boundary conditions \eqref{eq:neumann} and \eqref{eq:robin}, and the coupling conditions at the extremities of the fractures.

\subsection{Finite volume discretization}\label{sec:discretization}
\subsubsection{Mesh}\label{sec:discretization:mesh}

\begin{figure}[H]
\centering
\begin{subfigure}[t]{0.48\textwidth}
    \centering
    \begin{tikzpicture}[x=0.255\linewidth, y=0.255\linewidth,
        gridblue/.style={draw={rgb,255:red,51;green,102;blue,255}},
        celllabel/.style={text={rgb,255:red,51;green,102;blue,255}},
        frac/.style={black, line width=0.8pt},
        fracnode/.style={circle, fill=black, inner sep=0pt, minimum size=5pt},
        fraclabel/.style={font=\footnotesize\itshape, inner sep=2pt}]
    \fill[gray!15] (1,1) rectangle (2,2);
    \foreach \t in {0,1,2,3} \draw[gridblue, line width=1.6pt, line cap=rect] (\t,0) -- (\t,3) (0,\t) -- (3,\t);
    \draw[black, dashed, line width=1pt] (1,1) rectangle (2,2);
    \foreach \I/\J/\x/\y in {1/3/0.55/2.64, 2/3/1.5/2.38, 3/3/2.5/2.38,
                             1/2/0.28/1.24, 2/2/1.5/1.355, 3/2/2.5/1.355,
                             1/1/0.55/0.34, 2/1/1.5/0.34, 3/1/2.5/0.34}
        \node[celllabel] at (\x,\y) {(\I,\J)};
    \draw[-{Stealth[length=5pt]}, line width=0.8pt] (0,3) -- (0,3.65) node[pos=0.85, left] {J};
    \draw[-{Stealth[length=5pt]}, line width=0.8pt] (3,0) -- (3.65,0) node[pos=0.85, above] {I};
    \coordinate (a1) at (0.37,2.32);
    \coordinate (a6) at (1.40,0.72);
    \coordinate (b1) at (0.45,1.61);
    \coordinate (b4) at (1.66,1.74);
    \coordinate (c1) at (1.66,2.83);
    \coordinate (c3) at (2.41,2.57);
    \coordinate (a2) at (intersection of a1--a6 and 0,2--3,2);
    \coordinate (a3) at (intersection of a1--a6 and b1--b4);
    \coordinate (a4) at (intersection of a1--a6 and 1,0--1,3);
    \coordinate (a5) at (intersection of a1--a6 and 0,1--3,1);
    \coordinate (b3) at (intersection of b1--b4 and 1,0--1,3);
    \coordinate (c2) at (intersection of c1--c3 and 2,0--2,3);
    \draw[frac] (a1) -- (a2) node[fraclabel, midway, above right] {1};
    \draw[frac] (a2) -- (a3) node[fraclabel, midway, above right] {2};
    \draw[frac] (a3) -- (a4) node[fraclabel, midway, below left] {3};
    \draw[frac] (a4) -- (a5) node[fraclabel, midway, above right] {4};
    \draw[frac] (a5) -- (a6) node[fraclabel, midway, above right] {5};
    \draw[frac] (b1) -- (a3) node[fraclabel, midway, below] {6};
    \draw[frac] (a3) -- (b3) node[fraclabel, midway, above] {7};
    \draw[frac] (b3) -- (b4) node[fraclabel, midway, above] {8};
    \draw[frac] (c1) -- (c2) node[fraclabel, midway, above right] {9};
    \draw[frac] (c2) -- (c3) node[fraclabel, midway, above right] {10};
    \foreach \p in {a1,a2,a3,a4,a5,a6,b1,b3,b4,c1,c2,c3}
        \node[fracnode] at (\p) {};
    \end{tikzpicture}
    \caption{Grid and fractures.}\label{fig:mesh:grid}
\end{subfigure}\hfill
\begin{subfigure}[t]{0.48\textwidth}
    \centering
    \begin{tikzpicture}[x=0.84\linewidth, y=0.84\linewidth,
        gridblue/.style={draw={rgb,255:red,51;green,102;blue,255}},
        celllabel/.style={text={rgb,255:red,51;green,102;blue,255}}]
    \fill[gray!15] (0,0) rectangle (1,1);
    \draw[gridblue, line width=2pt] (0,0) rectangle (1,1);
    \node[celllabel, font=\Large] at (0.475,0.175) {$(I,J)=(2,2)$};
    \node at (0.56,0.32) {$\varphi_m^{I,J},\ \sigma_m^{I,J}$};
    \coordinate (i) at (0,0.678);
    \coordinate (j) at (0.627,0.742);
    \draw[gray, line width=0.8pt, -{Stealth[length=6pt]}] (j) -- ($(i)!1.27!(j)$) coordinate (xk);
    \draw[black, line width=1.2pt] (i) -- (j);
    \node[circle, fill=black, inner sep=0pt, minimum size=7pt] at (i) {};
    \node[circle, fill=black, inner sep=0pt, minimum size=7pt] at (j) {};
    \node[below=4pt] at ($(i)!0.52!(j)$) {$k=8$};
    \node[above right=3pt and 1pt] at (i) {$\varphi_f^{i_k}$};
    \node[below right=2pt and 0pt] at (i) {$x_k=0$};
    \node[above=4pt] at ($(i)!0.52!(j)$) {$\sigma_f^k,\ e_f^k,\ \alpha^k$};
    \node[above right=3pt and -3pt] at (j) {$\varphi_f^{j_k}$};
    \node[below=4pt] at (j) {$x_k=L_k$};
    \node[below right=0pt and 0pt] at (xk) {$x_k$};
    \coordinate (i4) at (0,0.341);
    \coordinate (j4) at (0.220,0);
    \draw[black, line width=1.2pt] (i4) -- (j4);
    \node[circle, fill=black, inner sep=0pt, minimum size=7pt] at (i4) {};
    \node[circle, fill=black, inner sep=0pt, minimum size=7pt] at (j4) {};
    \end{tikzpicture}
    \caption{Zoom on the cell $(2,2)$.}\label{fig:mesh:zoom}
\end{subfigure}
\caption{Discretization of the domain (modified from \cite{Roubinet2014}). (a) Cartesian grid of the rock matrix, with the cell coordinates $(I,J)$ in blue, and fracture segments obtained by cutting the fractures of Figure~\ref{fig:fracture-network} along the grid edges; the black numbers are the indices $k$ of the fracture segments and the black dots are the nodes. (b) Zoom on the cell $(2,2)$ (shaded in (a)), containing the fracture segment $k=8$, unknown $\varphi_m^{I,J}$ and conductivity $\sigma_m^{I,J}$ of the cell, unknowns $\varphi_f^{i_k}$ and $\varphi_f^{j_k}$ at the fracture segment nodes, and parameters $\sigma_f^k$, $e_f^k$, and $\alpha_k$ ($\alpha_k$ is given in Appendix~\ref{app:alpha}), as well as abscissa $x_k$, of the fracture segment.}\label{fig:mesh}
\end{figure}
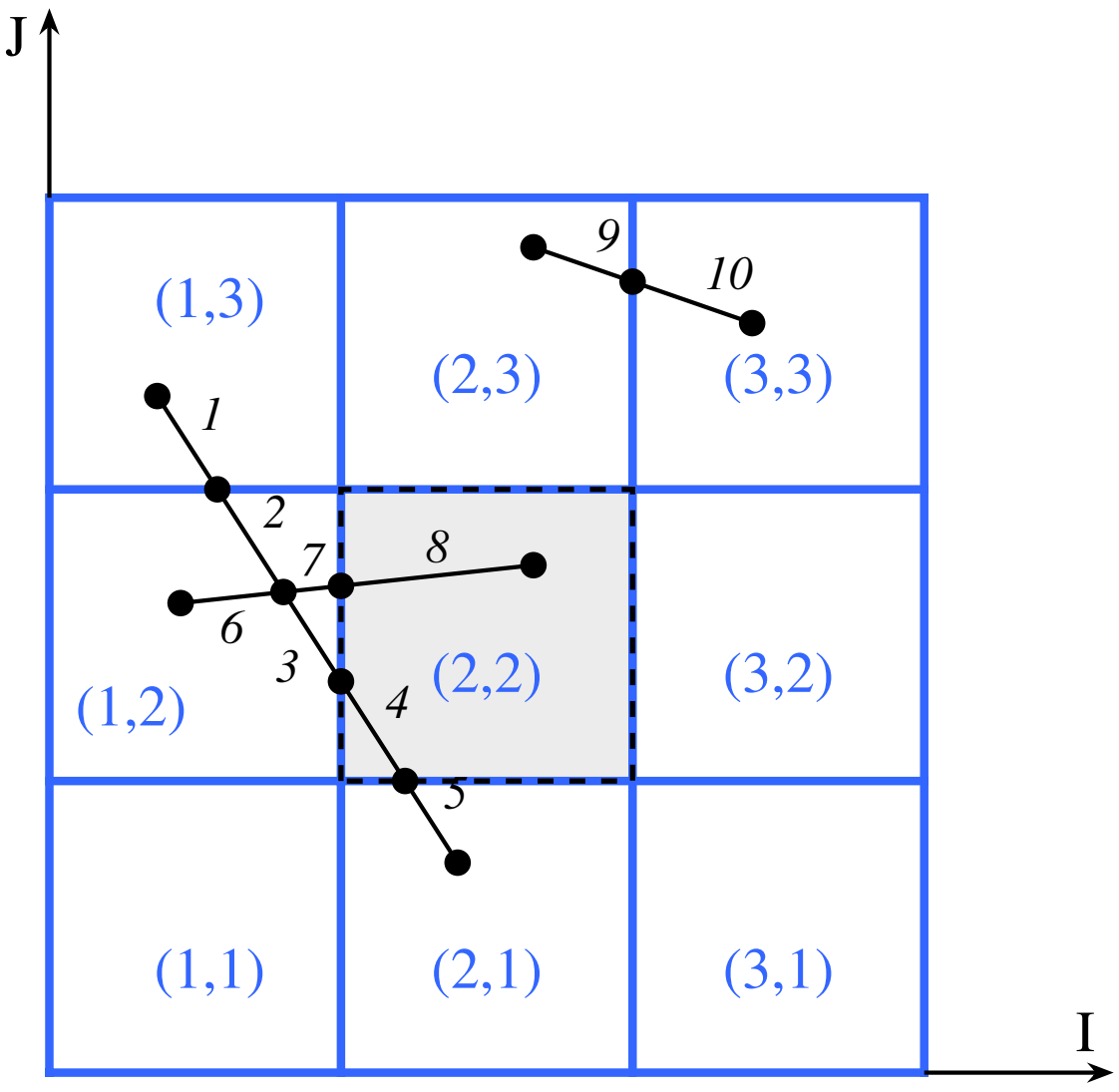
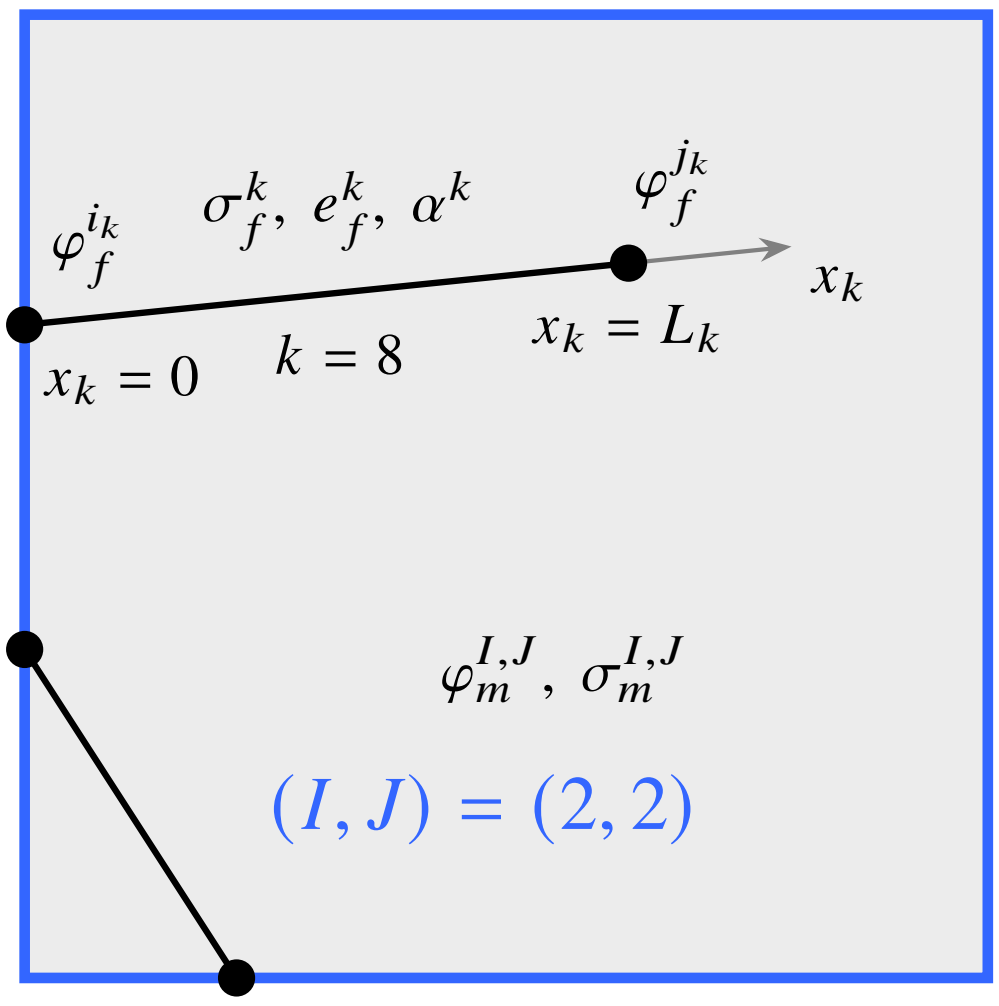

The rock matrix is discretized with a Cartesian grid of $\Omega$ made of $N_x\times N_z$ rectangular cells of size $\Delta x\times\Delta z$, with $\Delta x=L_x/N_x$ and $\Delta z=L_z/N_z$. Each cell is identified by its coordinates $(I,J)\in\{1,\dots,N_x\}\times\{1,\dots,N_z\}$, $I$ increasing from west to east and $J$ from south to north (Figure~\ref{fig:mesh:grid}); the cell corresponding to $(I,J)$ is denoted by $V_{I,J}$, and the conductivity $\sigma_m$ is approximated by a constant value $\sigma_m^{I,J}$ on $V_{I,J}$.

The fractures introduced Section~\ref{sec:model:continuous} are then cut along the edges of the grid, as illustrated in Figure~\ref{fig:mesh:grid}. \emph{From now on, the term ``fracture'' refers to the pieces resulting from this cutting}: each fracture of Section~\ref{sec:model:continuous} is split into several fracture segments, each being entirely contained in a single cell. For instance, the fracture $2$ of Figure~\ref{fig:fracture-network} is split into the fractures $3$, $4$ and $5$ of Figure~\ref{fig:mesh:grid}. With a slight abuse of notation, $N_f$ now denotes the number of these fractures, and the notations of Section~\ref{sec:model:continuous} are kept: the fracture $k\in\{1,\dots,N_f\}$ has extremities $i_k$ and $j_k$, called nodes, length $L_k$, abscissa $x_k\in[0,L_k]$ (see Figure~\ref{fig:mesh:zoom}), aperture $e_f^k$ and conductivity $\sigma_f^k$ inherited from the fracture of Section~\ref{sec:model:continuous} it belongs to. Its exchange coefficient $\alpha^k$ depends on the geometry of the fracture inside the cell containing it (as explained in Appendix~\ref{app:alpha}). We denote by $V(k)\in\{1,\dots,N_x\}\times\{1,\dots,N_z\}$ the indices of this cell, i.e., $V(k)=(I,J)$ if and only if $f_k\subset V_{I,J}$.

We denote by $\mathcal{N}$ the set of nodes, which contains the extremities of the fractures of Section~\ref{sec:model:continuous} and their intersections with the edges of the grid. For a node $i\in\mathcal{N}$, $\mathcal{S}_i=\{k\in\{1,\dots,N_f\}\,|\,i\in\{i_k,j_k\}\}$ is the set of the indices of the fractures having $i$ as an extremity. Each fracture $k\in\mathcal{S}_i$ satisfies either $i=i_k$ or $i=j_k$. Finally, for each cell $V_{I,J}$, $\mathcal{S}_{I,J}=\{k\in\{1,\dots,N_f\}\,|\,f_k\subset V_{I,J}\}$ is the set of the indices of the fractures contained in $V_{I,J}$.

\subparagraph{Unknowns}\label{sec:discretization:unknowns}

The unknowns of the discrete scheme are
\begin{itemize}[label=\textbullet]
  \item one unknown $\varphi_m^{I,J}$ per cell $V_{I,J}$, representing a constant approximation in $V_{I,J}$ of the matrix potential $\phi_m$ in the cell,
  \item one unknown $\varphi_f^i$ per node $i\in\mathcal{N}$, representing the fracture potential at $i$.
\end{itemize}

\subsubsection{Analytical solution along a fracture}\label{sec:discretization:analytical}

Since the matrix potential is approximated by a constant on each cell, it is constant along each fracture $k$, and equal to $\varphi_m^{I,J}$ where $(I,J)=V(k)$. Equation \eqref{eq:fracture-ode} is then a linear second-order ODE with constant coefficients, which can be integrated explicitly: its solution with end values $\varphi_f^{i_k}$ and $\varphi_f^{j_k}$ is, for all $x_k\in[0,L_k]$,
\begin{equation}\label{eq:phi_f}
\phi_f^k(x_k)=C^{i_k}(x_k)\,\varphi_f^{i_k}+C^{j_k}(x_k)\,\varphi_f^{j_k}+C^{(I,J)}(x_k)\,\varphi_m^{I,J},
\end{equation}
where $C^{i_k}$, $C^{j_k}$ and $C^{(I,J)}$ are analytical functions that depend on the characteristics of the fracture and on the wavenumber $\omega$, given in Appendix~\ref{app:phi_f}. The potential in the fracture network is therefore entirely determined by the unknowns at the nodes and in the cells; the equations associated with these unknowns are presented below.

\subsubsection{Equations at the fracture nodes}\label{sec:discretization:nodes}

At each node $i\in\mathcal{N}$, the conservation of current is expressed by a modified Kirchhoff law \cite{Caballero2017}. It is obtained by integrating \eqref{eq:poisson} over the intersection zone of the fractures of $\mathcal{S}_i$, approximated here by a square of side $\bar{e}_i$, the mean aperture of these fractures, and by applying the divergence theorem. Neglecting the exchange with the rock matrix over this small zone, this gives
\begin{equation}\label{eq:kirchhoff}
\omega^2\bar{\sigma}_i\bar{e}_i^2\,\varphi_f^i-\sum_{k\in\mathcal{S}_i}\sigma_f^ke_f^k\,\partial_i\phi_f^k=0,
\qquad
\partial_i\phi_f^k=
\begin{cases}
\dfrac{d\phi_f^k}{dx_k}(0) & \text{if $i=i_k$},\\[2ex]
-\dfrac{d\phi_f^k}{dx_k}(L_k) & \text{if $i=j_k$},
\end{cases}
\end{equation}
where $\bar{\sigma}_i$ is the mean conductivity of the fractures of $\mathcal{S}_i$, and $\partial_i\phi_f^k$ is the derivative of $\phi_f^k$ at the node $i$ in the direction pointing away from $i$ (hence the minus sign when $i=j_k$). At the extremity of a fracture\DR{,} which is not connected to any other fracture, $\mathcal{S}_i$ contains a single fracture. At the nodes located on a grid edge, this relation is a consistent approximation of the continuity of the current along the fracture.

By \eqref{eq:phi_f}, each derivative $\partial_i\phi_f^k$ is a linear combination of $\varphi_f^{i_k}$, $\varphi_f^{j_k}$ and $\varphi_m^{V(k)}$. Plugging these expressions into \eqref{eq:kirchhoff} leads to the node equation
\begin{equation}\label{eq:node-equation}
P_i\,\varphi_f^i-\sum_{\substack{k\in\mathcal{S}_i\\ i=i_k}}T_k\,\varphi_f^{j_k}-\sum_{\substack{k\in\mathcal{S}_i\\ i=j_k}}T_k\,\varphi_f^{i_k}-\sum_{k\in\mathcal{S}_i}Q_k\,\varphi_m^{V(k)}=0,
\end{equation}
where the coefficients $P_i$, $T_k$ and $Q_k$ depend on the wavenumber $\omega$ and on the characteristics of the fractures, but not on the position $s$ of the source; their expressions are given in Appendix~\ref{app:nodes}.

\subsubsection{Equations in the cells}\label{sec:discretization:cells}

For each cell $V_{I,J}$, we denote by $B_{I,J}$ its boundary and by $\vec{n}_{B_{I,J}}$ the outward unit normal vector on $B_{I,J}$. Integrating \eqref{eq:matrix-pde} over $V_{I,J}$ and applying the divergence theorem gives
\begin{equation}\label{eq:FVM}
-\int_{B_{I,J}}(\sigma_m\GRAD\phi_m)\cdot\vec{n}_{B_{I,J}}\,dS
+\omega^2\int_{V_{I,J}}\sigma_m\phi_m\,dV
+\sum_{k\in\mathcal{S}_{I,J}}\int_0^{L_k}\alpha^k\big(\phi_m-\phi_f^k(x_k)\big)\,dx_k
=\frac{I}{2}\,\delta_{(x_s,z_s)}(V_{I,J}).
\end{equation}

\subparagraph{Reaction term.}
Owing to our approximation of $\phi_m$ that is constant in $V_{I,J}$, the second term of \eqref{eq:FVM} is approximated by
\begin{equation*}
\omega^2\int_{V_{I,J}}\sigma_m\phi_m\,dV\approx\omega^2\sigma_m^{I,J}\varphi^{I,J}_m\Delta x\Delta z.
\end{equation*}

\subparagraph{Exchange term.}
In the third term, $\phi_m$ is also replaced by $\varphi_m^{I,J}$ and $\phi_f^k$ by \eqref{eq:phi_f}, so that the integral over each fracture $k\in\mathcal{S}_{I,J}$ can be written $M_k\varphi_m^{I,J}+F_k\varphi_f^{i_k}+G_k\varphi_f^{j_k}$, where the coefficients $M_k$, $F_k$ and $G_k$ depend on $\omega$ and on the characteristics of the fracture $k$ (see Appendix~\ref{app:cells:exchange}, and Appendix~\ref{app:alpha} for the exchange coefficient $\alpha^k$).

\subparagraph{Diffusive term.}
The boundary $B_{I,J}$ of each cell $(I,J)$ is made of four faces $F_d$, indexed by their direction $d\in\{W,E,S,N\}$ (west, east, south, north). Each face $F_d$ has length $\ell_d$ ($\ell_d=\Delta z$ for $d\in\{W,E\}$ and $\ell_d=\Delta x$ for $d\in\{S,N\}$), and $\Delta_d$ denotes the size of the cell in the direction normal to $F_d$ ($\Delta_d=\Delta x$ for $d\in\{W,E\}$ and $\Delta_d=\Delta z$ for $d\in\{S,N\}$). When $F_d$ is shared with a neighbouring cell, $\varphi_m^d$ denotes the unknown of this cell, i.e.,
\begin{equation*}
\varphi_m^W=\varphi_m^{I-1,J},\qquad
\varphi_m^E=\varphi_m^{I+1,J},\qquad
\varphi_m^S=\varphi_m^{I,J-1},\qquad
\varphi_m^N=\varphi_m^{I,J+1},
\end{equation*}
and, by convention, $\varphi_m^d=0$ when $F_d\subset\partial\Omega$.

The first term of \eqref{eq:FVM} is then split over the four faces of the cell, and the flux across each face is approximated by
\begin{equation}\label{eq:flux-approx}
-\int_{F_d}(\sigma_m\GRAD\phi_m)\cdot\vec{n}_{B_{I,J}}\,d\ell\approx\tau_d(s)\,\big(\varphi_m^{I,J}-\varphi_m^d\big),
\end{equation}
where the coefficient $\tau_d(s)$ depends on the nature of the face:
\begin{equation*}
\tau_d(s)=
\begin{cases}
\sigma_m^d & \text{if $F_d$ is an interior face},\\
0 & \text{if $F_d\subset\partial\Omega_N$},\\
\sigma_m^{I,J}\,\dfrac{2\Gamma_s^d\,\ell_d}{2+\Gamma_s^d\Delta_d} & \text{if $F_d\subset\partial\Omega_R$}.
\end{cases}
\end{equation*}
\begin{itemize}[label=\textbullet]
  \item \emph{Interior face}: \eqref{eq:flux-approx} is a two-point finite volume approximation; the coefficients $\sigma_m^d$ are given in Appendix~\ref{app:cells:interior}.
  \item \emph{Face on $\partial\Omega_N$}: the Neumann condition \eqref{eq:neumann} gives a vanishing flux.
  \item \emph{Face on $\partial\Omega_R$}: the Robin condition \eqref{eq:robin} is discretized with a ghost-cell approach, as in \cite{Caballero2017}, $\Gamma_s^d$ being the value of $\Gamma_s$ at the midpoint of $F_d$. The flux then only involves $\varphi_m^{I,J}$, which is consistent with the convention $\varphi_m^d=0$.
\end{itemize}
Only the coefficients $\tau_d(s)$ of the faces on $\partial\Omega_R$ depend on the position $s$ of the source.

\subparagraph{Cell equation.}
Plugging these approximations into \eqref{eq:FVM} leads, for every cell of the grid, to
\begin{equation}\label{eq:modified-FVM}
\begin{aligned}
&\Big(\sum_{d\in\{W,E,S,N\}}\tau_d(s)+\omega^2\sigma_m^{I,J}\Delta x\Delta z+\sum_{k\in\mathcal{S}_{I,J}}M_k\Big)\varphi_m^{I,J}
-\sum_{d\in\{W,E,S,N\}}\tau_d(s)\,\varphi_m^d\\
&\qquad+\sum_{k\in\mathcal{S}_{I,J}}\big(F_k\varphi_f^{i_k}+G_k\varphi_f^{j_k}\big)
=\frac{I}{2}\,\delta_{(x_s,z_s)}(V_{I,J}).
\end{aligned}
\end{equation}
By the convention $\varphi_m^d=0$ for the faces on $\partial\Omega$, this equation covers interior cells as well as cells touching $\partial\Omega$.

\subsubsection{Global linear system}\label{sec:discretization:system}

Gathering the node equations \eqref{eq:node-equation} for all $i\in\mathcal{N}$ and the cell equations \eqref{eq:modified-FVM} for all $(I,J)\in\{1,\dots,N_x\}\times\{1,\dots,N_z\}$, the problem reads
\begin{equation*}
A(\omega,s)\,\varphi=b(s),
\end{equation*}
where $\varphi$ is the vector gathering the $N_xN_z$ cell unknowns $\varphi_m^{I,J}$ and the $|\mathcal{N}|$ node unknowns $\varphi_f^i$, $A(\omega,s)$ is the sparse matrix of the coefficients of \eqref{eq:node-equation} and \eqref{eq:modified-FVM}, and $b(s)$ is the right-hand side.

The matrix $A(\omega,s)$ depends on the wavenumber $\omega$ through all the coefficients involving $\omega$, but its dependence on the position $s$ of the source is limited:
\begin{itemize}[label=\textbullet]
  \item the node equations \eqref{eq:node-equation} do not depend on $s$;
  \item in the cell equations \eqref{eq:modified-FVM}, $s$ only appears through the coefficients $\tau_d(s)$ of the faces $F_d\subset\partial\Omega_R$; since $\varphi_m^d=0$ for these faces, they only contribute to the diagonal coefficient of $\varphi_m^{I,J}$.
\end{itemize}
Hence only the diagonal entries of $A(\omega,s)$ associated with the cells touching $\partial\Omega_R$ depend on $s$. Finally, $b(s)$ has a single non-zero entry, equal to $I/2$, associated with the cell containing the source.

\subsection{Static condensation approach}\label{sec:static-condensation}
\subsubsection{Full method}
As seen in Sections~\ref{sec:geophysical-strategy} and~\ref{sec:Model}, computing the potential approximations corresponding to a forward problem requires to solve several linear systems of the form $A(\omega,s)\varphi=b(s)$, where $A$ is a square matrix whose size is the number of unknowns, $\varphi$ is the vector of unknowns and $b$ is the right-hand side of the linear system. The matrix $A$ depends on the wavenumber $\omega$ and on the source position $s$.\\
The classical way to solve these systems is to build $A$ and $b$ for each source position $s$, and then to solve the system. We call this method, presented in  Algorithm~\ref{alg:FM}, the \emph{full method} (FM). It builds and solves the full system $|\mathcal{S}|\times|\mathcal{W}|$ times. 

\begin{algorithm}[H]
\caption{Full method (FM)}\label{alg:FM}
\begin{algorithmic}[1]
\Require grid, fracture network, set of sources $\mathcal{S}$, set of wavenumbers $\mathcal{W}$
\Ensure solution $\varphi_{s,\omega}$ for each $(s,\omega)\in\mathcal{S}\times\mathcal{W}$
\For{each source $s\in\mathcal{S}$}
    \State assemble the right-hand side $b(s)$
    \For{each wavenumber $\omega\in\mathcal{W}$}
        \State assemble the full matrix $A(\omega,s)$ 
        \State solve $A(\omega,s)\,\varphi_{s,\omega}=b(s)$
        \State store $\varphi_{s,\omega}$
    \EndFor
\EndFor
\end{algorithmic}
\end{algorithm}

\subsubsection{Static condensation method}
\begin{figure}[H]
\centering
\begin{tikzpicture}[scale=0.45]
    \fill[yellow!50] (0,0) rectangle (11,10);
    \fill[red!40] (0,0) rectangle (1,10);
    \fill[red!40] (10,0) rectangle (11,10);
    \fill[red!40] (0,0) rectangle (11,1);
    \draw[blue] (0,0) grid (11,10);
    \foreach \x in {2.5,4.5,6.5,8.5} {
        \foreach \y in {1.5,2.5,...,9.5} {
            \fill[red] (\x,\y) circle (2.5pt);
        }
    }
\end{tikzpicture}
\caption{The positions of the sources (red dots) only affect the lines of the matrix corresponding to the boundary (red) cells. The lines corresponding to the interior (yellow) cells are not affected by the source positions.}\label{fig:source-dependence}
\end{figure}
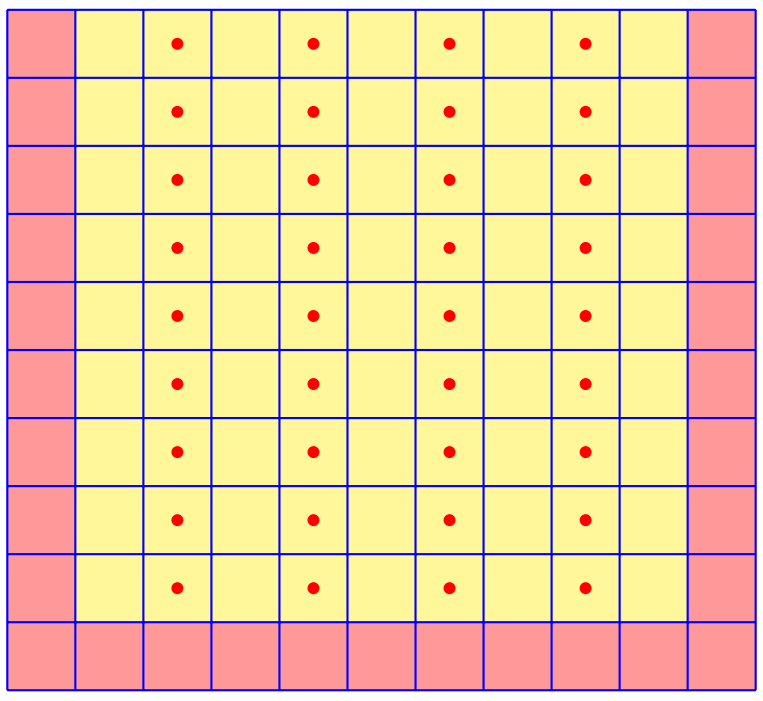

The static condensation method (SCM) reduces the size of the linear systems to solve. We start from a simple remark: most of the coefficients of $A(\omega,s)$ do not depend on the source position $s$. As shown in Figure~\ref{fig:source-dependence}, only the rows of $A$ for the boundary cells depend on $s$.

In the SCM, we split the vector of unknowns $\varphi$ into two parts: $\varphi_{\mathrm{b}}$, the unknowns associated with the boundary cells (in red in Figure~\ref{fig:source-dependence}), and $\varphi_{\mathrm{i}}$, the unknowns of the other cells and of the fracture nodes. The linear system $A(\omega,s)\varphi=b(s)$ can be written in blocks as
\begin{equation*}
\begin{pmatrix}A_{\mathrm{ii}}(\omega) & A_{\mathrm{ib}}(\omega)\\
A_{\mathrm{bi}}(\omega) & A_{\mathrm{bb}}(\omega,s)\end{pmatrix}\begin{pmatrix}\varphi_{\mathrm{i}}\\\varphi_{\mathrm{b}}\end{pmatrix}=\begin{pmatrix}b_{\mathrm{i}}(s)\\b_{\mathrm{b}}(s)\end{pmatrix}.
\end{equation*}
Only the blocks $A_{\mathrm{bb}}$, $b_{\mathrm{i}}$ and $b_{\mathrm{b}}$ depend on the source position $s$.
Equation \eqref{eq:modified-FVM} shows that only the diagonal coefficients of the boundary cells depend on $s$.
$A_{\mathrm{bb}}(\omega,s)$ can thus be written as a sum of two matrices: \begin{equation}\label{eq:Abb:splitting}
A_{\mathrm{bb}}(\omega,s)=\widehat{A}_{\mathrm{bb}}(\omega)+D_{\mathrm{bb}}(\omega,s),
\end{equation}
where $\widehat{A}_{\mathrm{bb}}(\omega)$ does not depend on $s$ and $D_{\mathrm{bb}}(\omega,s)$ is a diagonal matrix that contains the dependence on $s$.
The idea of the SCM is to eliminate the interior unknowns $\varphi_{\mathrm{i}}$ to get a smaller system on the boundary unknowns $\varphi_{\mathrm{b}}$. It can be shown that $A$ is symmetric positive definite, so in particular $A_{\mathrm{ii}}(\omega)$ is invertible and the first rows block gives the interior unknowns from the boundary ones:
\begin{equation}\label{eq:interior-elimination}
\varphi_{\mathrm{i}}=A_{\mathrm{ii}}(\omega)^{-1}\left(b_{\mathrm{i}}(s)-A_{\mathrm{ib}}(\omega)\varphi_{\mathrm{b}}\right).
\end{equation}
We plug this expression in the second rows block, $A_{\mathrm{bi}}(\omega)\varphi_{\mathrm{i}}+A_{\mathrm{bb}}(\omega,s)\varphi_{\mathrm{b}}=b_{\mathrm{b}}(s)$, and we get
\begin{equation*}
A_{\mathrm{bi}}(\omega)A_{\mathrm{ii}}(\omega)^{-1}\left(b_{\mathrm{i}}(s)-A_{\mathrm{ib}}(\omega)\varphi_{\mathrm{b}}\right)+A_{\mathrm{bb}}(\omega,s)\varphi_{\mathrm{b}}=b_{\mathrm{b}}(s).
\end{equation*}
Gathering the terms in $\varphi_{\mathrm{b}}$ and using the splitting \eqref{eq:Abb:splitting}, we obtain a source-independent Schur complement of $A_{\mathrm{ii}}(\omega)$:
\begin{equation*}
S(\omega)=\widehat{A}_{\mathrm{bb}}(\omega)-A_{\mathrm{bi}}(\omega)A_{\mathrm{ii}}(\omega)^{-1}A_{\mathrm{ib}}(\omega).
\end{equation*}
The reduced system is then
\begin{equation}\label{eq:reduced-system}
\left(S(\omega)+D_{\mathrm{bb}}(\omega,s)\right)\varphi_{\mathrm{b}}=b_{\mathrm{b}}(s)-A_{\mathrm{bi}}(\omega)A_{\mathrm{ii}}(\omega)^{-1}b_{\mathrm{i}}(s).
\end{equation}
Its size is only the number of boundary cells, and only its diagonal terms and right-hand side depend on the source. When $\varphi_{\mathrm{b}}$ is known, \eqref{eq:interior-elimination} is used to recover $\varphi_{\mathrm{i}}$.
The steps of the SCM are given in Algorithm~\ref{alg:SCM}.

\begin{algorithm}[H]
\caption{Static condensation method (SCM)}\label{alg:SCM}
\begin{algorithmic}[1]
\Require grid, fracture network, set of sources $\mathcal{S}$, set of wavenumbers $\mathcal{W}$
\Ensure solution $\varphi_{s,\omega}$ for each $(s,\omega)\in\mathcal{S}\times\mathcal{W}$
\For{each wavenumber $\omega\in\mathcal{W}$}
    \State assemble the source-independent blocks $A_{\mathrm{ii}}(\omega)$, $A_{\mathrm{ib}}(\omega)$, $A_{\mathrm{bi}}(\omega)$, $\widehat{A}_{\mathrm{bb}}(\omega)$ \label{line:assemble}
    \State factorize $A_{\mathrm{ii}}(\omega)$ (for inversion) \label{line:fac}
    \State compute the Schur complement $S(\omega)=\widehat{A}_{\mathrm{bb}}(\omega)-A_{\mathrm{bi}}(\omega)A_{\mathrm{ii}}(\omega)^{-1}A_{\mathrm{ib}}(\omega)$ \label{line:schur}
    \For{each source $s\in\mathcal{S}$}
        \State assemble the diagonal matrix $D_{\mathrm{bb}}(\omega,s)$ and the right-hand side $b_{\mathrm{i}}(s)$, $b_{\mathrm{b}}(s)$
        \State solve $\left(S(\omega)+D_{\mathrm{bb}}(\omega,s)\right)\varphi_{\mathrm{b}}=b_{\mathrm{b}}(s)-A_{\mathrm{bi}}(\omega)A_{\mathrm{ii}}(\omega)^{-1}b_{\mathrm{i}}(s)$ \label{line:solve}
        \State reconstruct $\varphi_{\mathrm{i}}=A_{\mathrm{ii}}(\omega)^{-1}\left(b_{\mathrm{i}}(s)-A_{\mathrm{ib}}(\omega)\varphi_{\mathrm{b}}\right)$
        \State store $\varphi_{s,\omega}=(\varphi_{\mathrm{i}},\varphi_{\mathrm{b}})$
    \EndFor
\EndFor
\end{algorithmic}
\end{algorithm}

\subsubsection{Analysis of the computational cost}
The benefit of the SCM appears when the sizes of the objects involved are compared. For a grid of $N\times N$ cells, $n_{\mathrm{b}}$ denotes the number of boundary unknowns and $n_{\mathrm{i}}$ the sum of the number of interior unknowns and the number of the $|\mathcal{N}|$ fracture nodes. Then
$$
n_{\mathrm{b}}=3N-2=\mathcal{O}(N),
\qquad
n_{\mathrm{i}}=N^2-n_{\mathrm{b}}+|\mathcal{N}|=\mathcal{O}(N^2),
$$
since, for a given fracture network, the number of nodes $|\mathcal{N}|$ only grows like the number of cells crossed by the fractures, i.e., like $N$.

In the FM, each of the $|\mathcal{S}|\times|\mathcal{W}|$ linear systems involves a sparse matrix of size $(n_{\mathrm{i}}+n_{\mathrm{b}})\times(n_{\mathrm{i}}+n_{\mathrm{b}})$, i.e.,\ $\mathcal{O}(N^2)\times\mathcal{O}(N^2)$, which has to be assembled and factorized. In the SCM, the large sparse block $A_{\mathrm{ii}}(\omega)$, of size $n_{\mathrm{i}}\times n_{\mathrm{i}}$, i.e., $\mathcal{O}(N^2)\times\mathcal{O}(N^2)$, is assembled and factorized only once per wavenumber (lines~\ref{line:assemble} and~\ref{line:fac} of Algorithm~\ref{alg:SCM}). The $|\mathcal{S}|\times|\mathcal{W}|$ remaining solves (line~\ref{line:solve}) involve the reduced systems \eqref{eq:reduced-system}, of size $n_{\mathrm{b}}\times n_{\mathrm{b}}$, i.e., $\mathcal{O}(N)\times\mathcal{O}(N)$. The reconstruction of $\varphi_{\mathrm{i}}$ by \eqref{eq:interior-elimination} then only requires forward and backward substitutions with the factorization of $A_{\mathrm{ii}}(\omega)$, which is already available. In summary, the FM performs $|\mathcal{S}|\times|\mathcal{W}|$ factorizations of $\mathcal{O}(N^2)\times\mathcal{O}(N^2)$ sparse matrices, whereas the SCM performs only $|\mathcal{W}|$ such factorizations, and $|\mathcal{S}|\times|\mathcal{W}|$ factorizations of $\mathcal{O}(N)\times\mathcal{O}(N)$ matrices.

This computational gain has a cost in memory. The matrix $A(\omega,s)$ is sparse: each row has only a few nonzero coefficients, so its storage grows linearly with the number of unknowns, i.e.,e like $N^2$. Since $A_{\mathrm{ii}}(\omega)^{-1}$ is full and it is used to compute $A_{\mathrm{ii}}^{-1}(\omega)A_{\mathrm{ib}}(\omega)$, the storage grows like $N^3$: $A_{\mathrm{ii}}^{-1}(\omega)A_{\mathrm{ib}}(\omega)$ is the largest object of the SCM. It is expected that SCM saves computing time at the price of a memory cost, which grows like $N^3$, instead of $N^2$ for the FM. Note however that this memory increase is independent of the number of sources, while the gain in computational time for SCM is expected to grow with $|\mathcal S|$.

\section{Results}\label{sec:numerical-results}

\subsection{Impact and analysis on the forward model}\label{sec:forward-results}

\subsubsection{Test case and protocol}

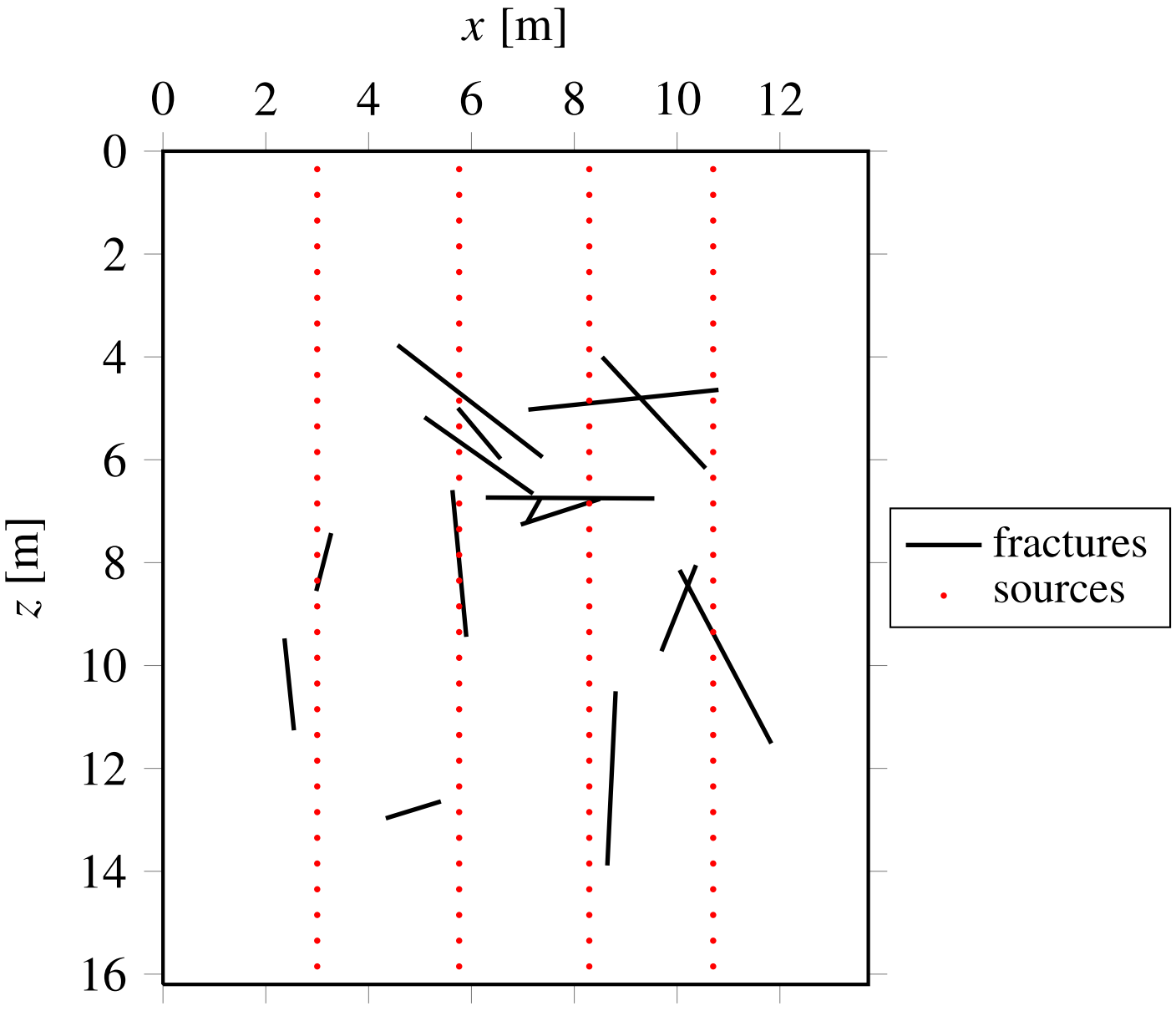
\begin{figure}[H]
\centering
\begin{tikzpicture}
\begin{axis}[
    axis equal image,
    y dir=reverse,
    xticklabel pos=upper, xlabel near ticks,
    width=0.6\linewidth,
    xmin=0, xmax=13.72, ymin=0, ymax=16.2,
    xlabel={$x$ [m]}, ylabel={$z$ [m]},
    tick align=outside,
    legend style={at={(1.03,0.5)}, anchor=west, font=\small}, legend cell align=left,
    clip=false,
]
\addplot[black, thick, forget plot] coordinates {(0,16.2) (0,0) (13.72,0) (13.72,16.2) (0,16.2)};
\addplot[black, line width=1pt] coordinates {(2.36277,9.47296) (2.5472,11.26022)};
\addlegendentry{fractures}
\addplot[black, line width=1pt, forget plot] coordinates {(5.40514,12.64187) (4.3338,12.97092)};
\addplot[black, line width=1pt, forget plot] coordinates {(10.80594,4.63983) (7.10648,5.02518)};
\addplot[black, line width=1pt, forget plot] coordinates {(8.80483,10.50086) (8.64347,13.88766)};
\addplot[black, line width=1pt, forget plot] coordinates {(5.73668,4.99368) (6.56689,5.98385)};
\addplot[black, line width=1pt, forget plot] coordinates {(7.34785,6.74333) (7.08056,7.21822)};
\addplot[black, line width=1pt, forget plot] coordinates {(5.08715,5.17227) (7.19779,6.65959)};
\addplot[black, line width=1pt, forget plot] coordinates {(4.56355,3.77111) (7.38144,5.94862)};
\addplot[black, line width=1pt, forget plot] coordinates {(10.0494,8.14313) (11.83296,11.51426)};
\addplot[black, line width=1pt, forget plot] coordinates {(8.49915,6.7619) (6.95992,7.25962)};
\addplot[black, line width=1pt, forget plot] coordinates {(8.5436,4.00267) (10.5545,6.16511)};
\addplot[black, line width=1pt, forget plot] coordinates {(3.27111,7.42605) (2.98224,8.55072)};
\addplot[black, line width=1pt, forget plot] coordinates {(10.36835,8.04904) (9.69689,9.72181)};
\addplot[black, line width=1pt, forget plot] coordinates {(5.63012,6.59024) (5.89998,9.44224)};
\addplot[black, line width=1pt, forget plot] coordinates {(6.27935,6.7343) (9.5584,6.75287)};
\addplot[only marks, mark=*, mark size=0.5pt, red] coordinates {(3,0.35) (3,0.85) (3,1.35) (3,1.85) (3,2.35) (3,2.85) (3,3.35) (3,3.85) (3,4.35) (3,4.85) (3,5.35) (3,5.85) (3,6.35) (3,6.85) (3,7.35) (3,7.85) (3,8.35) (3,8.85) (3,9.35) (3,9.85) (3,10.35) (3,10.85) (3,11.35) (3,11.85) (3,12.35) (3,12.85) (3,13.35) (3,13.85) (3,14.35) (3,14.85) (3,15.35) (3,15.85) (5.76091,0.35) (5.76091,0.85) (5.76091,1.35) (5.76091,1.85) (5.76091,2.35) (5.76091,2.85) (5.76091,3.35) (5.76091,3.85) (5.76091,4.35) (5.76091,4.85) (5.76091,5.35) (5.76091,5.85) (5.76091,6.35) (5.76091,6.85) (5.76091,7.35) (5.76091,7.85) (5.76091,8.35) (5.76091,8.85) (5.76091,9.35) (5.76091,9.85) (5.76091,10.35) (5.76091,10.85) (5.76091,11.35) (5.76091,11.85) (5.76091,12.35) (5.76091,12.85) (5.76091,13.35) (5.76091,13.85) (5.76091,14.35) (5.76091,14.85) (5.76091,15.35) (5.76091,15.85) (8.29225,0.35) (8.29225,0.85) (8.29225,1.35) (8.29225,1.85) (8.29225,2.35) (8.29225,2.85) (8.29225,3.35) (8.29225,3.85) (8.29225,4.35) (8.29225,4.85) (8.29225,5.35) (8.29225,5.85) (8.29225,6.35) (8.29225,6.85) (8.29225,7.35) (8.29225,7.85) (8.29225,8.35) (8.29225,8.85) (8.29225,9.35) (8.29225,9.85) (8.29225,10.35) (8.29225,10.85) (8.29225,11.35) (8.29225,11.85) (8.29225,12.35) (8.29225,12.85) (8.29225,13.35) (8.29225,13.85) (8.29225,14.35) (8.29225,14.85) (8.29225,15.35) (8.29225,15.85) (10.7021,0.35) (10.7021,0.85) (10.7021,1.35) (10.7021,1.85) (10.7021,2.35) (10.7021,2.85) (10.7021,3.35) (10.7021,3.85) (10.7021,4.35) (10.7021,4.85) (10.7021,5.35) (10.7021,5.85) (10.7021,6.35) (10.7021,6.85) (10.7021,7.35) (10.7021,7.85) (10.7021,8.35) (10.7021,8.85) (10.7021,9.35) (10.7021,9.85) (10.7021,10.35) (10.7021,10.85) (10.7021,11.35) (10.7021,11.85) (10.7021,12.35) (10.7021,12.85) (10.7021,13.35) (10.7021,13.85) (10.7021,14.35) (10.7021,14.85) (10.7021,15.35) (10.7021,15.85)};
\addlegendentry{sources}
\end{axis}
\end{tikzpicture}
\caption{Configuration of the test case: domain of $13.72\,\mathrm{m}\times 16.2\,\mathrm{m}$, network of $15$ fractures (black segments) and $128$ electrodes used as source positions (red dots) in $4$ boreholes.}\label{fig:test-case}
\end{figure}

We compare the full method (FM, Algorithm~\ref{alg:FM}) and the static condensation method (SCM, Algorithm~\ref{alg:SCM}) on a test case close to a field configuration, shown in Figure~\ref{fig:test-case}. This configuration is inspired from the site experiment conducted in \cite{Levy2022}, whose electrical data are used for inverting fracture properties in \cite{Lelimouzin2024}. The fracture network has been generated by a uniform law on the fracture length, the fracture orientation and the position of the center.

The rock matrix is discretized with a uniform grid of $N\times N$ cells, with $N$ from $50$ to $700$, leading to matrix sizes ranging from $2\,500$ to $490\,000$. The number of fracture unknowns grows from $181$ ($N=50$) to $2\,086$ ($N=700$), i.e., about $3N$, which represents from $6.8\%$ to $0.4\%$ of all the unknowns. With Robin conditions on three sides, there are $3N-2$ boundary unknowns which depend on the source, i.e., from $148$ to $2\,098$. This is less than $1.5\%$ of all the unknowns for $N\ge 200$, and $0.4\%$ for $N=700$.

For each grid, we run both methods three times and we give the mean wall time of the three runs. We measure the wall time of the computation of the potential for all sources and wavenumbers. All runs are done on the same laptop (Intel Core Ultra 7 165U processor).

In practice, the computations for the different sources are independent, and our code parallelize the loop over the sources in both algorithms. In the FM, it is the outer loop of Algorithm~\ref{alg:FM}: each thread builds and solves the full systems of its own sources. In the SCM, it is the inner loop of Algorithm~\ref{alg:SCM}: for each wavenumber $\omega$, the factorization of $A_{\mathrm{ii}}(\omega)$ and the Schur complement $S(\omega)$ are computed once, and then they are shared by all the threads, which solve the reduced systems of their own sources. In our tests, the loop on the sources is run on $14$ threads for both methods.

\subsubsection{Impact of the grid size on the computing time}

\begin{table}[H]
\centering
\small
\begin{tabular}{rrrrrr}
\toprule
$N$ & matrix cells & boundary unknowns & FM [s] & SCM [s] & speed-up\\
\midrule
 50 &   2\,500 &    148 &   0.38 &   0.12 & 3.10\\
100 &  10\,000 &    298 &   1.24 &   0.62 & 2.02\\
150 &  22\,500 &    448 &   3.13 &   1.86 & 1.69\\
200 &  40\,000 &    598 &   7.69 &   4.42 & 1.74\\
250 &  62\,500 &    748 &  16.16 &   8.39 & 1.93\\
300 &  90\,000 &    898 &  31.74 &  14.92 & 2.13\\
350 & 122\,500 & 1\,048 &  54.29 &  23.07 & 2.35\\
400 & 160\,000 & 1\,198 &  83.15 &  34.51 & 2.41\\
450 & 202\,500 & 1\,348 & 132.58 &  47.10 & 2.81\\
500 & 250\,000 & 1\,498 & 206.77 &  68.06 & 3.04\\
550 & 302\,500 & 1\,648 & 302.00 &  92.25 & 3.27\\
600 & 360\,000 & 1\,798 & 411.63 & 123.12 & 3.34\\
650 & 422\,500 & 1\,948 & 532.86 & 160.45 & 3.32\\
700 & 490\,000 & 2\,098 & 644.83 & 202.81 & 3.18\\
\bottomrule
\end{tabular}
\caption{Wall time of the FM and SCM ($N_s=128$ sources, $N_\omega=4$ wavenumbers) as a function of the grid size $N\times N$ averaged over $3$ runs. The speed-up is the ratio of the mean time FM/SCM.}\label{tab:time-vs-discretization}
\end{table}
\begin{remark}\label{rem:choice.mean.median}
The standard deviation of the wall time over the three runs is small: about $1\%$ of the mean time in median, and less than $3.5\%$ for all the grids of Table~\ref{tab:time-vs-discretization}. The wall time is thus stable and the mean time is a good indicator of the performance of the methods. This remark applies to all the following results, with one exception: for the FM with $N_s\ge 276$ sources (Figure~\ref{fig:time-vs-sources}), one of the three runs is sometimes about $25\%$ slower than the two others, which gives a standard deviation up to $16\%$ of the mean time. For this study, we therefore keep the median time, which is not affected by these outliers.
\end{remark}
\pgfplotstableread{
N  cells  tDM      sDM   tSCM     sSCM  speedup
100   10000     1.243  0.043    0.617  0.012  2.02
150   22500     3.134  0.094    1.857  0.022  1.69
200   40000     7.691  0.132    4.423  0.082  1.74
250   62500    16.159  0.445    8.386  0.186  1.93
300   90000    31.741  0.093   14.918  0.031  2.13
350  122500    54.291  0.601   23.070  0.343  2.35
400  160000    83.150  0.165   34.515  0.315  2.41
450  202500   132.580  0.423   47.101  0.299  2.81
500  250000   206.771  2.459   68.057  0.207  3.04
550  302500   301.997  1.095   92.254  0.287  3.27
600  360000   411.634  3.856  123.118  1.169  3.34
650  422500   532.860  3.472  160.454  1.177  3.32
700  490000   644.829  1.931  202.808  0.803  3.18
}\timesdiscretization

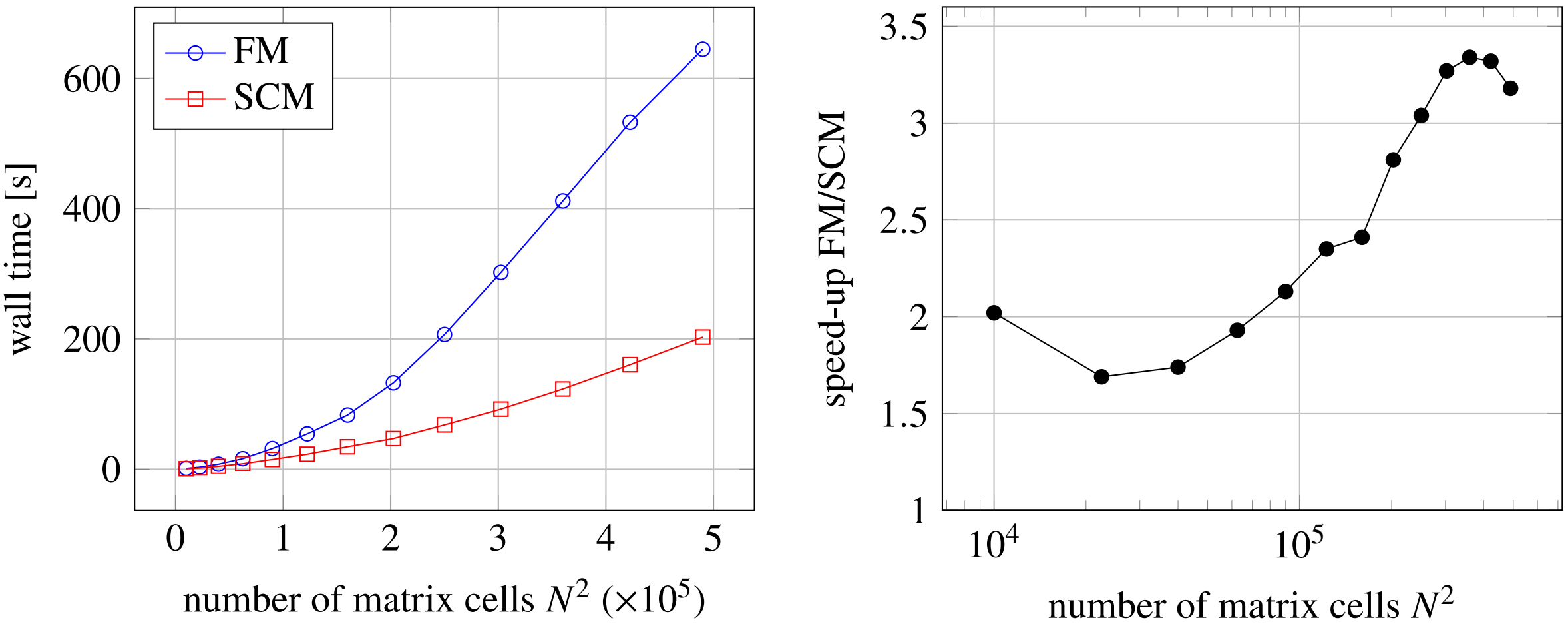
\begin{figure}[H]
\centering
\begin{subfigure}{0.49\linewidth}
\centering
\begin{tikzpicture}
\begin{axis}[
    width=\linewidth, height=0.85\linewidth,
    scaled x ticks=base 10:-5,
    xtick scale label code/.code={},
    xlabel={number of matrix cells $N^2$ ($\times 10^{5}$)},
    ylabel={wall time [s]},
    legend pos=north west, legend cell align=left,
    grid=major,
]
\addplot[blue, mark=o]
    table[x=cells, y=tDM] {\timesdiscretization};
\addlegendentry{FM}
\addplot[red, mark=square]
    table[x=cells, y=tSCM] {\timesdiscretization};
\addlegendentry{SCM}
\end{axis}
\end{tikzpicture}
\caption{Mean wall time.}
\end{subfigure}
\hfill
\begin{subfigure}{0.49\linewidth}
\centering
\begin{tikzpicture}
\begin{semilogxaxis}[
    width=\linewidth, height=0.85\linewidth,
    xlabel={number of matrix cells $N^2$},
    ylabel={speed-up FM/SCM},
    ymin=1, ymax=3.6,
    grid=major,
]
\addplot[black, mark=*] table[x=cells, y=speedup] {\timesdiscretization};
\end{semilogxaxis}
\end{tikzpicture}
\caption{Speed-up.}
\end{subfigure}
\caption{(a) Wall time of the FM and SCM (mean over $3$ runs) and (b) speed-up as a function of the number of matrix cells.}\label{fig:time-vs-discretization}
\end{figure}

Table~\ref{tab:time-vs-discretization} and Figure~\ref{fig:time-vs-discretization} show that the SCM is faster than the FM for all grids. The time is reduced by $41\%$ to $70\%$, i.e., a speed-up between $1.69$ and $3.34$.

For $N\ge 150$, the speed-up grows with the grid size, from $1.69$ for $N=150$ to more than $3$ for $N\ge 500$, before a small decrease for $N=700$ (see Section~\ref{sec:memory}).
So the SCM scales better with the number of cells, and the gain grows with the resolution. This comes from the structure of the method: the number of boundary unknowns ($3N-2$) grows like the square root of the number of cells. So the reduced systems solved for each source remains small compared with the full systems that the FM builds and factorizes $512$ times.

\subsubsection{Influence of the number of sources}

The gain of the SCM comes from the operations shared by all the sources, so it depends on the number of sources $N_s$. To measure this, we fix the grid to $200\times 200$ cells and we run several simulations with a number of sources $N_s$ varying from $1$ to $500$. The sources are regularly placed in the $4$ boreholes between $z=0.35\,\mathrm{m}$ and $z=15.85\,\mathrm{m}$. Only 128 sources are used in practise, the cases up to 500 are for illustration of the method purposes only. The protocol is the same as before, with $3$ runs for each value of $N_s$, but we keep the median wall time instead of the mean, which is less sensitive to the occasional slow runs of the FM for large $N_s$ (see Remark \ref{rem:choice.mean.median}).

\pgfplotstableread{
Ns   tDM     sDM    tSCM   sSCM   speedup mDM  mSCM
1       1.788  0.055  2.862  0.025  0.62    0.06 0.44
4       1.863  0.053  2.878  0.013  0.65    0.11 0.46
12      2.133  0.086  2.972  0.038  0.72    0.26 0.51
20      2.516  0.024  3.073  0.015  0.82    0.30 0.53
28      2.948  0.074  3.169  0.017  0.93    0.30 0.54
36      3.227  0.081  3.251  0.057  0.99    0.30 0.56
44      3.589  0.057  3.344  0.025  1.07    0.30 0.55
52      4.024  0.038  3.411  0.025  1.18    0.30 0.57
60      4.451  0.062  3.530  0.077  1.26    0.30 0.58
68      4.788  0.088  3.617  0.044  1.32    0.30 0.59
76      5.122  0.025  3.671  0.008  1.40    0.30 0.60
84      5.396  0.095  3.897  0.069  1.38    0.30 0.61
92      5.994  0.110  3.856  0.089  1.55    0.30 0.62
100     6.276  0.101  4.006  0.064  1.57    0.30 0.63
108     6.611  0.081  4.055  0.057  1.63    0.30 0.64
116     7.170  0.142  4.193  0.068  1.71    0.30 0.65
124     7.339  0.061  4.216  0.028  1.74    0.30 0.66
132     7.901  0.090  4.311  0.078  1.83    0.30 0.67
140     8.166  0.081  4.339  0.007  1.88    0.30 0.67
148     8.649  0.029  4.509  0.053  1.92    0.30 0.69
156     8.910  0.185  4.523  0.058  1.97    0.30 0.69
164     9.371  0.049  4.666  0.060  2.01    0.30 0.71
172    10.071  0.084  4.662  0.078  2.16    0.30 0.72
180    10.323  0.137  4.796  0.095  2.15    0.30 0.72
188    10.758  0.075  4.909  0.106  2.19    0.30 0.74
196    11.162  0.119  5.012  0.093  2.23    0.30 0.74
204    11.528  0.174  5.115  0.081  2.25    0.30 0.76
212    11.812  0.206  5.312  0.075  2.22    0.30 0.77
220    12.485  0.154  5.218  0.120  2.39    0.30 0.78
228    12.917  0.057  5.244  0.042  2.46    0.30 0.78
236    13.292  0.194  5.327  0.027  2.50    0.30 0.79
244    13.807  0.296  5.409  0.009  2.55    0.30 0.80
252    14.226  0.122  5.521  0.042  2.58    0.30 0.81
260    14.637  0.116  5.625  0.106  2.60    0.30 0.82
268    14.992  0.159  5.661  0.045  2.65    0.30 0.83
276    15.494  1.783  5.738  0.078  2.70    0.30 0.84
284    15.678  0.034  5.867  0.109  2.67    0.30 0.85
292    16.385  2.315  5.929  0.134  2.76    0.30 0.86
300    16.477  0.283  5.959  0.036  2.77    0.30 0.87
320    17.633  2.547  6.161  0.151  2.86    0.30 0.89
340    18.328  0.352  6.422  0.089  2.85    0.30 0.92
360    19.660  1.914  6.521  0.097  3.02    0.30 0.94
380    20.748  3.607  6.727  0.104  3.08    0.30 0.96
400    21.961  2.933  7.077  0.206  3.10    0.30 0.99
420    22.404  0.342  7.121  0.101  3.15    0.30 1.01
440    23.814  3.600  7.278  0.200  3.27    0.30 1.04
460    24.896  1.833  7.458  0.063  3.34    0.30 1.06
480    25.508  3.108  7.660  0.096  3.33    0.30 1.09
500    26.576  3.264  7.813  0.098  3.40    0.30 1.10
}\timessources

\begin{figure}[H]
\centering
\begin{subfigure}{0.49\linewidth}
\centering
\begin{tikzpicture}
\begin{axis}[
    width=\linewidth, height=0.85\linewidth,
    xlabel={number of sources $N_s$},
    ylabel={wall time [s]},
    xmin=0, xmax=520, ymin=0,
    legend pos=north west, legend cell align=left,
    grid=major,
]
\addplot[blue, mark=o, mark size=1.2pt]
    table[x=Ns, y=tDM] {\timessources};
\addlegendentry{FM}
\addplot[red, mark=square, mark size=1.2pt]
    table[x=Ns, y=tSCM] {\timessources};
\addlegendentry{SCM}
\end{axis}
\end{tikzpicture}
\caption{Median wall time.}
\end{subfigure}
\hfill
\begin{subfigure}{0.49\linewidth}
\centering
\begin{tikzpicture}
\begin{axis}[
    width=\linewidth, height=0.85\linewidth,
    xlabel={number of sources $N_s$},
    ylabel={speed-up FM/SCM},
    xmin=0, xmax=520, ymin=0, ymax=4,
    grid=major,
]
\addplot[black, dashed, forget plot] coordinates {(0,1) (520,1)};
\addplot[black, mark=*, mark size=1.2pt] table[x=Ns, y=speedup] {\timessources};
\end{axis}
\end{tikzpicture}
\caption{Speed-up.}
\end{subfigure}
\caption{(a) Wall time of the FM and SCM and (b) speed-up as a function of the number of sources, on the $200\times 200$ grid ($N_\omega=4$ wavenumbers).}\label{fig:time-vs-sources}
\end{figure}
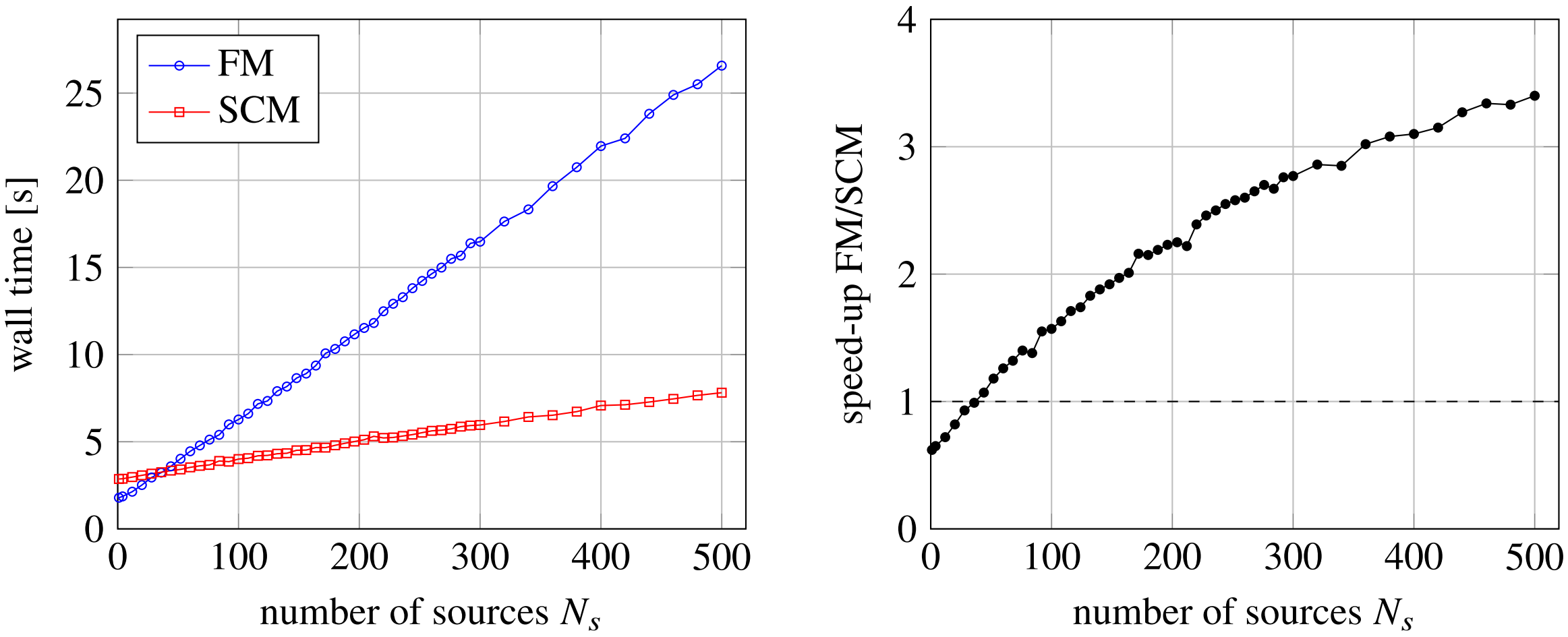

Figure~\ref{fig:time-vs-sources} shows that both times grow linearly with the number of sources, but with very different slopes. A least-squares fit gives $t_\mathrm{FM}$ and $t_\mathrm{SCM}$, the times in seconds of each method as a function of the number of sources $N_s$:
\begin{equation*}
t_{\mathrm{FM}}\approx 1.33+0.051\,N_s\ [\mathrm{s}],\qquad t_{\mathrm{SCM}}\approx 2.96+0.0100\,N_s\ [\mathrm{s}].
\end{equation*}
One more source costs about $51\,\mathrm{ms}$ with the FM, which builds and solves $N_\omega=4$ full systems, and about $10\,\mathrm{ms}$ with the SCM, which only solves the reduced systems and computes the interior unknowns. But the SCM has a larger overhead that does not depend on the sources ($\sim 3.0\,\mathrm{s}$ against $\sim 1.3\,\mathrm{s}$): this is the cost of the factorization of $A_{\mathrm{ii}}(\omega)$ and of the computation of the Schur complement $S(\omega)$. So the SCM is slower than the FM when there are few sources (speed-up of $0.62$ for one source). The two methods take the same time for $N_s\approx 37$: the speed-up is $0.93$ for $N_s=28$, $0.99$ for $N_s=36$ and $1.07$ for $N_s=44$. After this value, the speed-up grows with the number of sources, up to $3.40$ for $N_s=500$. There is a limit to this growth: when $N_s$ is large, the constant costs become negligible, and the speed-up gets close to the ratio of the two slopes, about $5.1$ on this grid.

\subsubsection{Influence of the number of fractures}

Finally, we study the influence of the density of the fracture network. We keep the $200\times 200$ grid and the $N_s=128$ sources, and let the number of fractures be $1$, then vary from $5$ to $100$ by steps of $5$. The considered fracture networks are nested: a $100$-fracture network is fixed and each intermediate network is obtained by selecting the first $N_f$ fractures in it. The first $15$ fractures are the ones in Figure~\ref{fig:test-case}. The remaining fractures are generated by a uniform law on the fracture length, the fracture orientation and the position of the center. The number of fracture nodes grows almost linearly with $N_f$, from $183$ for $5$ fractures to $3\,790$ for $100$ fractures, i.e.,\ about $38$ nodes per fracture. The protocol for measuring runtimes is the same as in the previous simulations: $3$ runs for each network, and we keep the mean wall time.

\pgfplotstableread{
Nf  tDM     sDM    tSCM    sSCM   speedup
1      5.049  0.318   3.003  0.031  1.68
5      6.071  0.117   3.058  0.071  1.99
10     6.303  0.130   3.567  0.043  1.77
15     7.619  0.146   4.264  0.015  1.79
20     8.700  0.136   4.943  0.119  1.76
25     9.122  0.196   5.808  0.033  1.57
30    10.935  0.056   6.916  0.185  1.58
35    12.720  0.143   8.819  0.238  1.44
40    14.616  0.101  10.633  0.244  1.37
45    16.041  0.123  11.952  0.149  1.34
50    18.211  0.133  14.005  0.051  1.30
55    21.451  0.442  16.643  0.430  1.29
60    23.469  0.508  18.184  0.391  1.29
65    25.931  0.150  21.008  0.382  1.23
70    28.711  0.178  23.312  0.035  1.23
75    32.311  0.330  27.438  0.251  1.18
80    36.174  0.357  30.107  0.177  1.20
85    40.543  0.392  33.873  0.380  1.20
90    44.277  0.515  38.312  0.434  1.16
95    46.416  0.133  39.693  0.243  1.17
100   49.827  0.683  42.899  0.984  1.16
}\timesfractures

\pgfplotstableread{
Nf  tInvFM  sInvFM tInvSCM sInvSCM speedupInv
1      4.958  0.316   2.979  0.036  1.66
5      5.822  0.093   2.881  0.062  2.02
10     5.569  0.134   2.863  0.006  1.95
15     6.184  0.134   2.887  0.018  2.14
20     6.602  0.118   2.825  0.046  2.34
25     6.064  0.042   2.870  0.036  2.11
30     6.911  0.114   2.867  0.040  2.41
35     6.973  0.132   2.888  0.022  2.41
40     7.312  0.109   2.961  0.011  2.47
45     7.188  0.119   3.020  0.030  2.38
50     7.214  0.197   2.940  0.007  2.45
55     7.802  0.024   3.000  0.026  2.60
60     8.302  0.132   3.016  0.026  2.75
65     8.546  0.057   3.019  0.030  2.83
70     8.755  0.138   3.062  0.037  2.86
75     8.954  0.201   3.093  0.039  2.89
80     9.673  0.271   3.108  0.017  3.11
85    10.291  0.300   3.142  0.023  3.27
90     9.886  0.251   3.159  0.011  3.13
95    10.228  0.170   3.160  0.014  3.24
100   10.952  0.554   3.187  0.029  3.44
}\timesfracturesinv

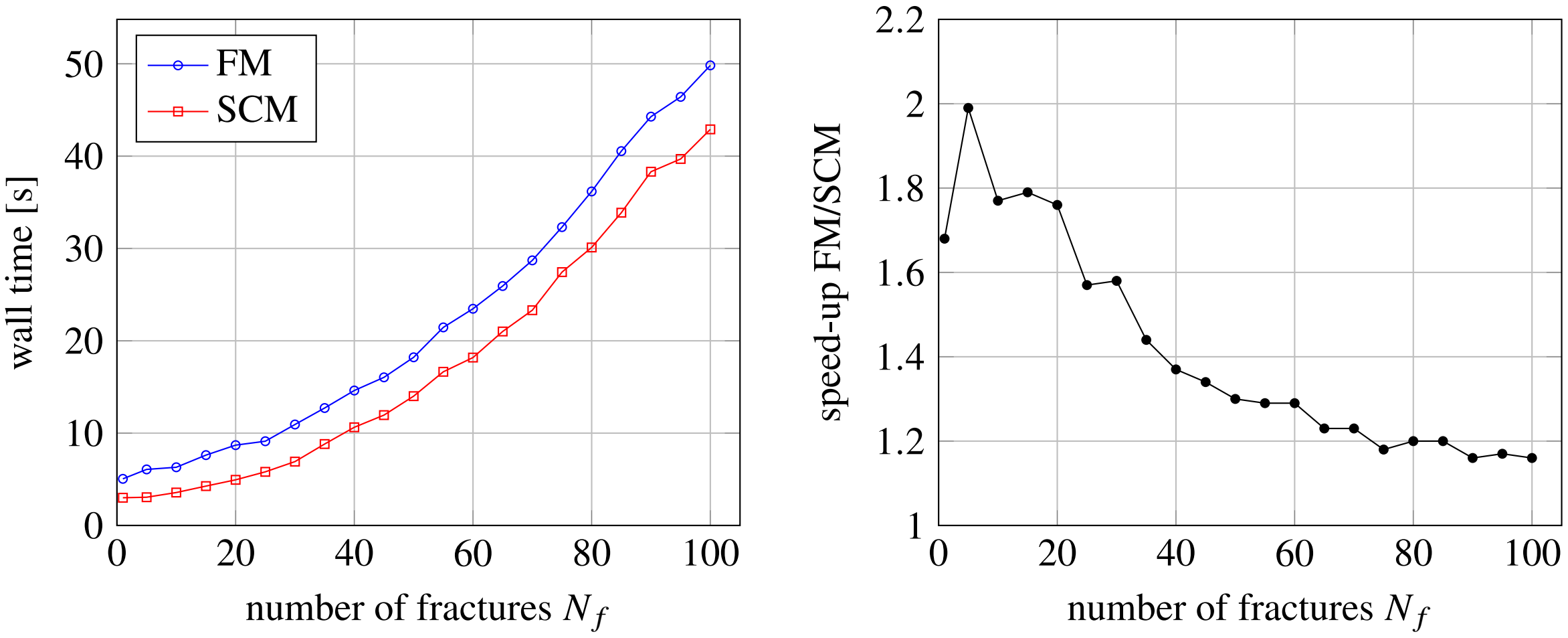
\begin{figure}[H]
\centering
\begin{subfigure}{0.49\linewidth}
\centering
\begin{tikzpicture}
\begin{axis}[
    width=\linewidth, height=0.85\linewidth,
    xlabel={number of fractures $N_f$},
    ylabel={wall time [s]},
    xmin=0, xmax=105, ymin=0,
    legend pos=north west, legend cell align=left,
    grid=major,
]
\addplot[blue, mark=o, mark size=1.2pt]
    table[x=Nf, y=tDM] {\timesfractures};
\addlegendentry{FM}
\addplot[red, mark=square, mark size=1.2pt]
    table[x=Nf, y=tSCM] {\timesfractures};
\addlegendentry{SCM}
\end{axis}
\end{tikzpicture}
\caption{Mean wall time.}
\end{subfigure}
\hfill
\begin{subfigure}{0.49\linewidth}
\centering
\begin{tikzpicture}
\begin{axis}[
    width=\linewidth, height=0.85\linewidth,
    xlabel={number of fractures $N_f$},
    ylabel={speed-up FM/SCM},
    xmin=0, xmax=105, ymin=1, ymax=2.2,
    grid=major,
]
\addplot[black, mark=*, mark size=1.2pt] table[x=Nf, y=speedup] {\timesfractures};
\end{axis}
\end{tikzpicture}
\caption{Speed-up.}
\end{subfigure}
\caption{(a) Wall time of the FM and SCM (mean over $3$ runs) and (b) speed-up as a function of the number of fractures, on the $200\times 200$ grid ($N_s=128$ sources, $N_\omega=4$ wavenumbers).}\label{fig:time-vs-fractures}
\end{figure}

Figure~\ref{fig:time-vs-fractures} shows that the SCM is faster than the FM for all networks, but the gain in terms of speed-up ratio decreases when the network is denser, from about $1.8$ to $2$ for the networks with few fractures ($5\le N_f\le 20$) to about $1.3$ for $45\le N_f\le 60$ and $1.2$ for the densest networks. For $N_f=15$, which is the network of Figure~\ref{fig:test-case}, we find again the times of Table~\ref{tab:time-vs-discretization} ($7.62\,\mathrm{s}$ and $4.26\,\mathrm{s}$, i.e.,\ a speed-up of $1.79$). The trend of the speed-up is explained by an overhead in the computing cost, due to the geometric processing of the fractures and to the computation of the coefficients of the system. This cost is dominant for dense networks and is common to both methods, which reduces the gain of the SCM.

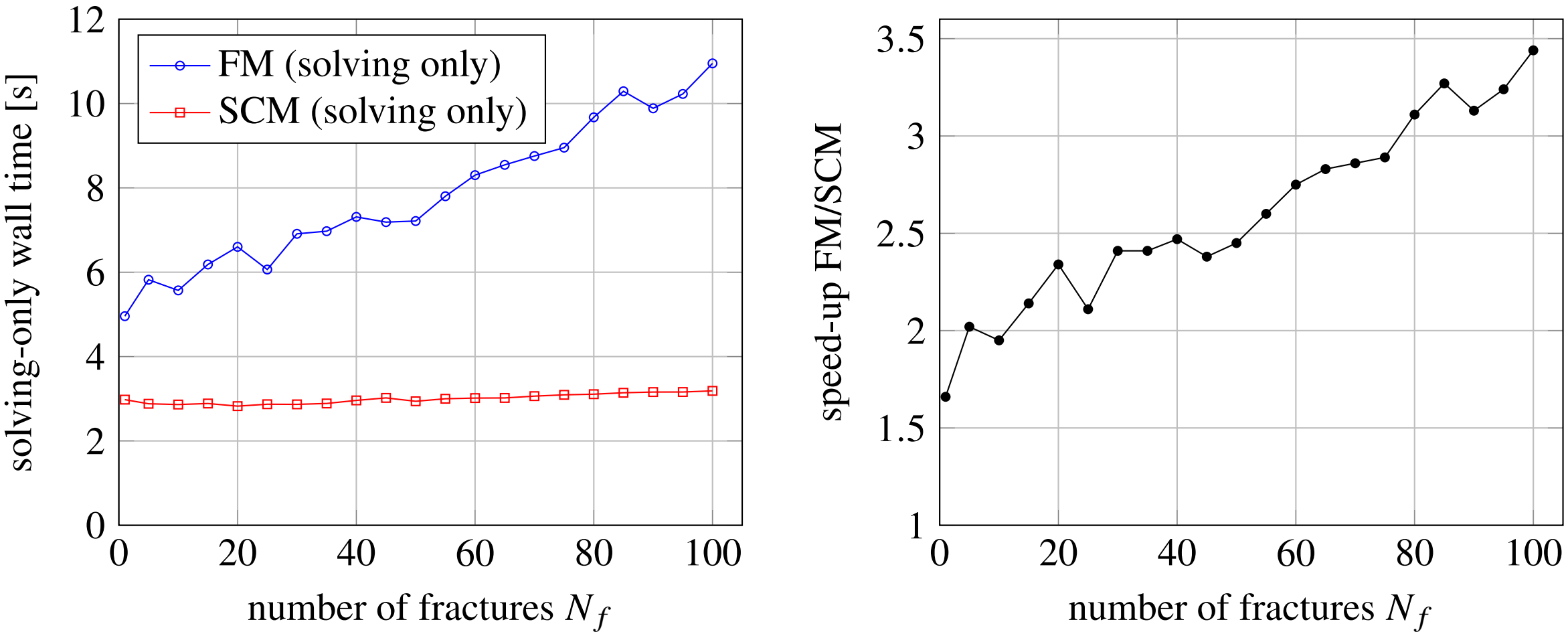
\begin{figure}[H]
\centering

\begin{subfigure}{0.49\linewidth}
\centering
\begin{tikzpicture}
\begin{axis}[
    width=\linewidth, height=0.85\linewidth,
    xlabel={number of fractures $N_f$},
    ylabel={solving-only wall time [s]},
    xmin=0, xmax=105, ymin=0, ymax=12,
    legend pos=north west, legend cell align=left,
    grid=major,
]
\addplot[blue, mark=o, mark size=1.2pt]
    table[x=Nf, y=tInvFM] {\timesfracturesinv};
\addlegendentry{FM (solving only)}
\addplot[red, mark=square, mark size=1.2pt]
    table[x=Nf, y=tInvSCM] {\timesfracturesinv};
\addlegendentry{SCM (solving only)}
\end{axis}
\end{tikzpicture}
\caption{Mean solving-only wall time.}
\end{subfigure}
\hfill
\begin{subfigure}{0.49\linewidth}
\centering
\begin{tikzpicture}
\begin{axis}[
    width=\linewidth, height=0.85\linewidth,
    xlabel={number of fractures $N_f$},
    ylabel={speed-up FM/SCM},
    xmin=0, xmax=105, ymin=1, ymax=3.6,
    grid=major,
]
\addplot[black, mark=*, mark size=1.2pt] table[x=Nf, y=speedupInv] {\timesfracturesinv};
\end{axis}
\end{tikzpicture}
\caption{Solving-only speed-up.}
\end{subfigure}
\caption{(a) Solving-only wall time of the FM and SCM (mean over $3$ runs) and (b) corresponding speed-up as a function of the number of fractures, on the $200\times 200$ grid ($N_s=128$ sources, $N_\omega=4$ wavenumbers).}\label{fig:time-vs-fractures-inversion}
\end{figure}

To isolate the cost of the solving linear system itself, Figure~\ref{fig:time-vs-fractures-inversion} focuses on the solving-only contribution, i.e.,\ the part of the computation devoted to the repeated forward solves of the linear systems. This second plot clarifies the trend: the benefit of the SCM is particularly clear in the solving phase, while the initialization and assembly costs remain of the same order for the two methods.

\subsubsection{Memory usage}\label{sec:memory}

As explained at the end of Section~\ref{sec:static-condensation}, the SCM replaces sparse matrices by dense ones, which has a cost in memory. To assess this cost, we report here maximum peak memory usages of the simulation over all runs (corresponding to each source), sampled every $0.2\,\mathrm{s}$.

\pgfplotstableread{
N   cells   mDM   mSCM
100   10000  0.07   0.17
150   22500  0.17   0.38
200   40000  0.30   0.67
250   62500  0.49   1.03
300   90000  0.73   1.92
350  122500  1.02   2.86
400  160000  1.35   3.90
450  202500  1.74   5.04
500  250000  2.25   6.58
550  302500  2.73   8.38
600  360000  3.30   10.13
650  422500  3.92   12.57
700  490000  4.63   13.12
}\memdiscretization

\begin{figure}[H]
\centering
\begin{tikzpicture}
\begin{axis}[
    width=0.6\linewidth, height=0.5\linewidth,
    scaled x ticks=base 10:-5,
    xtick scale label code/.code={},
    xlabel={number of matrix cells $N^2\cdot 10^{5}$},
    ylabel={peak memory [GB]},
    legend pos=north west, legend cell align=left,
    grid=major,
]
\addplot[blue, mark=o] table[x=cells, y=mDM] {\memdiscretization};
\addlegendentry{FM}
\addplot[red, mark=square] table[x=cells, y=mSCM] {\memdiscretization};
\addlegendentry{SCM}
\end{axis}
\end{tikzpicture}
\caption{Peak memory of the FM and of the SCM as a function of the grid size ($N_s=128$).}\label{fig:memory}
\end{figure}
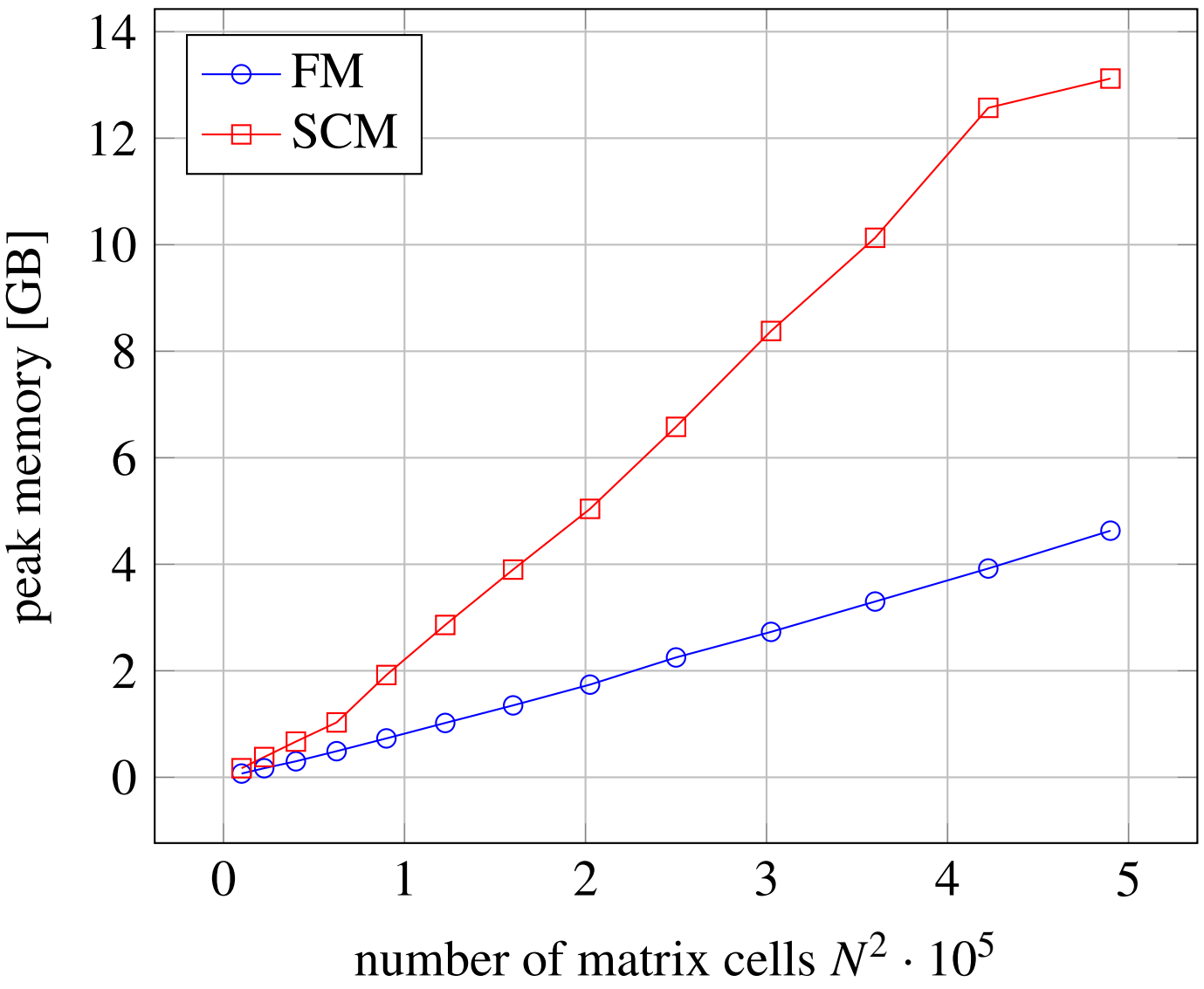

Figure~\ref{fig:memory} shows that the SCM always uses more memory than the FM. On the grids of Table~\ref{tab:time-vs-discretization}, the ratio goes from $2.2$ for $N=200$ to $3.1$ for $N=600$. For $N=600$, the SCM requires $10.1\,\mathrm{GB}$ and the FM $3.3\,\mathrm{GB}$. \comment{With a least-squares fit for $200\le N\le 600$, the memory of the FM grows like $(N^2)^{1.09}$, close to the linear growth expected for sparse matrices, and the memory of the SCM like $(N^2)^{1.26}$ \corr{}{}{[JD: je suis pas très fan de ces least-square fits, mais si tu veux les garder, ok]}.} The Schur complement is not the problem: for $N=600$, it is a dense matrix of size $1\,798\times 1\,798$, i.e., about $26\,\mathrm{MB}$. The largest object is the dense matrix $A_{\mathrm{ii}}(\omega)^{-1}A_{\mathrm{ib}}(\omega)$ needed to compute it. For $N=600$, it has about $361\,000\times 1\,798$ coefficients, i.e., about $5\,\mathrm{GB}$, half of the measured peak. So memory is the limit of the SCM: with the $11\,\mathrm{GB}$ available for these tests, the FM runs on the grid corresponding to $N=700$ with $4.6\,\mathrm{GB}$, whereas the SCM exceeds the available memory for $N\ge 650$ ($12.6\,\mathrm{GB}$ for $N=650$ and $13.1\,\mathrm{GB}$ for $N=700$). 
\begin{remark}
The considerations pertaining to the cost on memory of the SCM is only relevant for direct solvers. In fact, iterative solvers do not need to assemble the inverse of $A_{\mathrm{ii}}(\omega)$, and they can use preconditioners adapted to the reduced system \eqref{eq:reduced-system}. The memory cost of the SCM is then similar to that of the FM. In the simulations reported here, only direct solvers have been used; the study of FM vs.~SCM with iterative solver is left for a future work.
\end{remark}

\subsection{Application to geophysical inversion}\label{sec:inversion-chain}

We now test the SCM in a full inversion procedure. We use the inversion code MontpInv~\cite{Lelimouzin2024_code} on the Farum field data, with the $200\times 200$ grid. We run the inversion procedure twice, once with the FM and once with the SCM, with the same parameters and the same random seed. The runs are done on the IO cluster of the MESO@LR computing centre. As in Section~\ref{sec:forward-results}, the loop over the sources is parallelized in both methods. In practice, we use $16$ threads.

The two methods compute the same potentials, up to round-off errors. So the two inversions test the same fracture networks in the same order, and they reach the same final misfit. Only the computing time differs. To measure the gain, we plot the best misfit as a function of the computing time.

We do not use the total wall time of the chain. We only count the time spent in the C++ part of the code, which solves the forward problem (for details on the inversion code organization, please refer to \cite{Lelimouzin2024_code}). The rest of the code (reading the data, proposing new fracture networks, computing the misfit, writing the results) is the same for both methods and does not depend on the number of threads: it takes about $2.4\,\mathrm{h}$ in all our runs. Counting only the C++ time gives the cost that depends on the method.

\pgfplotstableread{
iter  tFM        tSCM       misfit
0     0.000000   0.000000   0.1279228
1     0.216882   0.110917   0.1279228
2     0.409101   0.202652   0.1279228
3     0.575292   0.285612   0.1279228
4     0.690110   0.343027   0.1279228
5     0.891648   0.444418   0.1186370
6     1.097049   0.541378   0.1186370
7     1.308173   0.640360   0.1186370
8     1.415559   0.690373   0.1186370
9     1.632815   0.792395   0.1186370
10    1.730589   0.837624   0.1186370
11    1.909030   0.919927   0.1186370
12    2.073104   0.994306   0.1186370
13    2.256605   1.080260   0.1186370
14    2.380496   1.137778   0.1153466
15    2.571828   1.227778   0.1081407
16    2.833238   1.353394   0.1024686
17    3.132880   1.498510   0.1020926
18    3.286790   1.573474   0.1007907
19    3.507153   1.680586   0.1007907
20    3.756536   1.801348   0.1007907
21    3.973035   1.906432   0.1007167
22    4.251891   2.040611   0.0996693
23    4.494042   2.158761   0.0989667
24    4.821485   2.323265   0.0989542
25    5.115388   2.472001   0.0989542
26    5.345027   2.586931   0.0989542
27    5.555823   2.693250   0.0979617
28    5.748746   2.789319   0.0979617
29    6.025539   2.928012   0.0974561
30    6.239590   3.036483   0.0974561
31    6.437262   3.135647   0.0974561
32    6.630325   3.232487   0.0967327
33    6.862750   3.350452   0.0947768
34    7.122995   3.481274   0.0940039
35    7.335336   3.584637   0.0938559
36    7.640051   3.734794   0.0929982
37    8.045928   3.941392   0.0929690
38    8.192614   4.015630   0.0927815
39    8.605427   4.226012   0.0924736
40    8.906398   4.381497   0.0924552
41    9.150040   4.505933   0.0915913
42    9.355212   4.613076   0.0913701
43    9.721116   4.804638   0.0913701
44    10.007813  4.954284   0.0913701
45    10.267709  5.090347   0.0911907
46    10.490799  5.206908   0.0911907
47    10.733563  5.334977   0.0911849
48    10.965177  5.457999   0.0910255
49    11.283355  5.629087   0.0909013
50    11.515521  5.753252   0.0908667
51    11.851932  5.937147   0.0908667
52    12.348459  6.208740   0.0897206
53    12.503506  6.293139   0.0897206
54    12.680000  6.388372   0.0897206
55    13.017149  6.573969   0.0891292
56    13.356316  6.759223   0.0891292
57    13.595052  6.890100   0.0891292
58    13.963360  7.088349   0.0882642
59    14.230230  7.232121   0.0881232
60    14.730007  7.505072   0.0873203
61    15.021625  7.664630   0.0873203
62    15.190503  7.755622   0.0873203
63    15.463989  7.903816   0.0873091
64    15.696676  8.030344   0.0872987
65    16.282685  8.353093   0.0869827
66    16.567192  8.508567   0.0869827
67    17.016328  8.755734   0.0866042
68    17.227178  8.871282   0.0866042
69    17.453007  8.995887   0.0866042
70    17.776041  9.173696   0.0866042
71    18.068375  9.336242   0.0866042
72    18.355846  9.495185   0.0866042
73    18.636362  9.648631   0.0866042
74    18.934704  9.813899   0.0866042
75    19.253554  9.989977   0.0866042
76    19.518529  10.136232  0.0866042
77    19.777245  10.279686  0.0866042
}\misfitiv

\pgfplotstableread{
iter  tFM        tSCM       misfit
0     0.000000   0.000000   0.1279228
1     0.117681   0.077055   0.1279228
2     0.223003   0.141799   0.1279228
3     0.314788   0.200530   0.1279228
4     0.378258   0.241210   0.1279228
5     0.490464   0.312919   0.1186370
6     0.607095   0.383422   0.1186370
7     0.725744   0.455117   0.1186370
8     0.786336   0.491423   0.1186370
9     0.908323   0.564488   0.1186370
10    0.962587   0.596744   0.1186370
11    1.062661   0.656335   0.1186370
12    1.154363   0.710717   0.1186370
13    1.257218   0.772646   0.1186370
14    1.326067   0.813893   0.1153466
15    1.432635   0.878548   0.1081407
16    1.580989   0.970170   0.1024686
17    1.752924   1.077474   0.1020926
18    1.841475   1.132864   0.1007907
19    1.969011   1.212395   0.1007907
20    2.112397   1.302033   0.1007907
21    2.237966   1.379991   0.1007167
22    2.400509   1.480278   0.0996693
23    2.542128   1.568813   0.0989667
24    2.734913   1.692840   0.0989542
25    2.908633   1.805416   0.0989542
26    3.043807   1.892215   0.0989542
27    3.168010   1.972210   0.0979617
28    3.282148   2.045252   0.0979617
29    3.445662   2.150009   0.0974561
30    3.573370   2.233195   0.0974561
31    3.690462   2.308878   0.0974561
32    3.805192   2.382773   0.0967327
33    3.943731   2.472979   0.0947768
34    4.099580   2.573799   0.0940039
35    4.226520   2.653927   0.0938559
36    4.409314   2.770811   0.0929982
37    4.655423   2.931875   0.0929690
38    4.744725   2.990328   0.0927815
39    4.997390   3.155186   0.0924736
40    5.182909   3.277096   0.0924552
41    5.333080   3.376146   0.0915913
42    5.461316   3.461730   0.0913701
43    5.689891   3.614321   0.0913701
44    5.868987   3.734393   0.0913701
45    6.031344   3.843245   0.0911907
46    6.170849   3.936745   0.0911907
47    6.323236   4.039445   0.0911849
48    6.469221   4.138235   0.0910255
49    6.671906   4.276499   0.0909013
50    6.820326   4.378173   0.0908667
51    7.036773   4.527546   0.0908667
52    7.354283   4.747465   0.0897206
53    7.453690   4.816176   0.0897206
54    7.566358   4.893929   0.0897206
55    7.782799   5.045065   0.0891292
56    8.000711   5.196123   0.0891292
57    8.153741   5.303116   0.0891292
58    8.387978   5.464850   0.0882642
59    8.558367   5.582255   0.0881232
60    8.879473   5.804702   0.0873203
61    9.066447   5.934778   0.0873203
62    9.175201   6.009290   0.0873203
63    9.351255   6.130756   0.0873091
64    9.502716   6.234399   0.0872987
65    9.881915   6.498515   0.0869827
66    10.066340  6.626751   0.0869827
67    10.357083  6.829190   0.0866042
68    10.493734  6.924089   0.0866042
69    10.641001  7.026834   0.0866042
70    10.850671  7.172860   0.0866042
71    11.041013  7.306574   0.0866042
72    11.227767  7.437181   0.0866042
73    11.409343  7.563433   0.0866042
74    11.603183  7.699648   0.0866042
75    11.810518  7.844252   0.0866042
76    11.982097  7.964521   0.0866042
77    12.150537  8.083018   0.0866042
}\misfitviii

\pgfplotstableread{
iter  tFM        tSCM       misfit
0     0.000000   0.000000   0.1279228
1     0.068794   0.058539   0.1279228
2     0.131061   0.108119   0.1279228
3     0.186034   0.153756   0.1279228
4     0.223906   0.185217   0.1279228
5     0.291851   0.241724   0.1186370
6     0.364302   0.299120   0.1186370
7     0.437387   0.356492   0.1186370
8     0.474796   0.385760   0.1186370
9     0.549080   0.444540   0.1186370
10    0.581853   0.469931   0.1186370
11    0.643245   0.517635   0.1186370
12    0.699226   0.560578   0.1186370
13    0.762563   0.610438   0.1186370
14    0.804251   0.643144   0.1153466
15    0.869401   0.695228   0.1081407
16    0.962409   0.769595   0.1024686
17    1.071199   0.856680   0.1020926
18    1.127350   0.902001   0.1007907
19    1.209066   0.967486   0.1007907
20    1.300532   1.040689   0.1007907
21    1.380966   1.104226   0.1007167
22    1.485895   1.186623   0.0996693
23    1.577742   1.259516   0.0989667
24    1.703781   1.361547   0.0989542
25    1.819386   1.455096   0.0989542
26    1.908209   1.526651   0.0989542
27    1.989785   1.592727   0.0979617
28    2.064788   1.653272   0.0979617
29    2.172698   1.740311   0.0974561
30    2.258206   1.809847   0.0974561
31    2.335639   1.872941   0.0974561
32    2.411365   1.934217   0.0967327
33    2.503362   2.009513   0.0947768
34    2.608228   2.094635   0.0940039
35    2.693054   2.162496   0.0938559
36    2.816516   2.262284   0.0929982
37    2.984088   2.400829   0.0929690
38    3.045137   2.451139   0.0927815
39    3.219176   2.594238   0.0924736
40    3.347948   2.700786   0.0924552
41    3.452394   2.786208   0.0915913
42    3.542444   2.860940   0.0913701
43    3.703735   2.994875   0.0913701
44    3.831057   3.100365   0.0913701
45    3.945654   3.195549   0.0911907
46    4.044811   3.277743   0.0911907
47    4.153130   3.367977   0.0911849
48    4.257366   3.455086   0.0910255
49    4.402393   3.577575   0.0909013
50    4.508762   3.667158   0.0908667
51    4.665220   3.799364   0.0908667
52    4.895020   3.995248   0.0897206
53    4.967190   4.056502   0.0897206
54    5.049081   4.125430   0.0897206
55    5.206325   4.259086   0.0891292
56    5.364593   4.394002   0.0891292
57    5.476166   4.488822   0.0891292
58    5.645669   4.631574   0.0882642
59    5.769173   4.735867   0.0881232
60    6.002288   4.933448   0.0873203
61    6.138835   5.049125   0.0873203
62    6.217763   5.115432   0.0873203
63    6.345580   5.223402   0.0873091
64    6.455708   5.316127   0.0872987
65    6.734142   5.551767   0.0869827
66    6.869936   5.666432   0.0869827
67    7.082678   5.846458   0.0866042
68    7.183086   5.931720   0.0866042
69    7.291895   6.023871   0.0866042
70    7.446820   6.155236   0.0866042
71    7.587130   6.274561   0.0866042
72    7.724286   6.390641   0.0866042
73    7.857900   6.503670   0.0866042
74    8.001539   6.626857   0.0866042
75    8.153436   6.756709   0.0866042
76    8.279489   6.864640   0.0866042
77    8.403264   6.970265   0.0866042
}\misfitxvi

\pgfplotstableread{
iter  tFM        tSCM       misfit
0     0.000000   0.000000   0.1279228
1     0.049588   0.060610   0.1279228
2     0.094768   0.113320   0.1279228
3     0.135782   0.160690   0.1279228
4     0.163514   0.193244   0.1279228
5     0.214072   0.251615   0.1186370
6     0.268579   0.309666   0.1186370
7     0.323285   0.367954   0.1186370
8     0.351263   0.397588   0.1186370
9     0.406629   0.457825   0.1186370
10    0.430735   0.483855   0.1186370
11    0.476446   0.532478   0.1186370
12    0.517992   0.576603   0.1186370
13    0.565050   0.627949   0.1186370
14    0.595846   0.661449   0.1153466
15    0.644459   0.715094   0.1081407
16    0.714795   0.790590   0.1024686
17    0.798109   0.878973   0.1020926
18    0.841408   0.924729   0.1007907
19    0.904678   0.990372   0.1007907
20    0.975292   1.064399   0.1007907
21    1.037496   1.128509   0.1007167
22    1.119182   1.211854   0.0996693
23    1.190862   1.285740   0.0989667
24    1.290328   1.389113   0.0989542
25    1.381627   1.484084   0.0989542
26    1.451641   1.556621   0.0989542
27    1.515991   1.623751   0.0979617
28    1.575316   1.685185   0.0979617
29    1.660388   1.773735   0.0974561
30    1.728356   1.843908   0.0974561
31    1.789921   1.907640   0.0974561
32    1.849948   1.969647   0.0967327
33    1.923828   2.045872   0.0947768
34    2.007697   2.132603   0.0940039
35    2.075261   2.201413   0.0938559
36    2.174194   2.302965   0.0929982
37    2.309792   2.442736   0.0929690
38    2.359529   2.493627   0.0927815
39    2.501346   2.638317   0.0924736
40    2.607113   2.746021   0.0924552
41    2.692499   2.832482   0.0915913
42    2.766783   2.908401   0.0913701
43    2.901015   3.043573   0.0913701
44    3.006569   3.149942   0.0913701
45    3.101458   3.245894   0.0911907
46    3.183944   3.328645   0.0911907
47    3.273941   3.419625   0.0911849
48    3.360606   3.508032   0.0910255
49    3.482784   3.631895   0.0909013
50    3.572106   3.721654   0.0908667
51    3.704283   3.855118   0.0908667
52    3.898486   4.051804   0.0897206
53    3.959450   4.113880   0.0897206
54    4.028447   4.183394   0.0897206
55    4.161434   4.317323   0.0891292
56    4.295753   4.452185   0.0891292
57    4.390002   4.547711   0.0891292
58    4.533443   4.692253   0.0882642
59    4.637329   4.797943   0.0881232
60    4.835235   4.997764   0.0873203
61    4.951161   5.114429   0.0873203
62    5.017608   5.181052   0.0873203
63    5.126091   5.289624   0.0873091
64    5.218992   5.383256   0.0872987
65    5.455547   5.620847   0.0869827
66    5.571203   5.736535   0.0869827
67    5.752366   5.918503   0.0866042
68    5.838274   6.004587   0.0866042
69    5.930962   6.097088   0.0866042
70    6.063466   6.229342   0.0866042
71    6.183260   6.349413   0.0866042
72    6.300712   6.467421   0.0866042
73    6.414381   6.581105   0.0866042
74    6.537375   6.703662   0.0866042
75    6.667906   6.833919   0.0866042
76    6.775523   6.941685   0.0866042
77    6.882397   7.048527   0.0866042
}\misfitxxxii

\pgfplotstableread{
iter  tFM        tSCM       misfit
0     0.000000   0.000000   0.1279228
1     0.052037   0.091448   0.1279228
2     0.098559   0.165787   0.1279228
3     0.140297   0.232210   0.1279228
4     0.168982   0.278252   0.1279228
5     0.221059   0.359380   0.1186370
6     0.276440   0.434750   0.1186370
7     0.331830   0.512335   0.1186370
8     0.360147   0.551381   0.1186370
9     0.416556   0.632187   0.1186370
10    0.441133   0.668447   0.1186370
11    0.487457   0.733167   0.1186370
12    0.529484   0.791863   0.1186370
13    0.577296   0.860733   0.1186370
14    0.608695   0.906953   0.1153466
15    0.658315   0.979231   0.1081407
16    0.729848   1.076606   0.1024686
17    0.814369   1.188991   0.1020926
18    0.858445   1.247476   0.1007907
19    0.922403   1.331027   0.1007907
20    0.993952   1.425074   0.1007907
21    1.056868   1.506840   0.1007167
22    1.139220   1.611705   0.0996693
23    1.211681   1.704525   0.0989667
24    1.312349   1.834092   0.0989542
25    1.404715   1.952030   0.0989542
26    1.475345   2.042515   0.0989542
27    1.540589   2.126298   0.0979617
28    1.600509   2.202769   0.0979617
29    1.686664   2.312712   0.0974561
30    1.755349   2.399768   0.0974561
31    1.817548   2.479009   0.0974561
32    1.878274   2.555988   0.0967327
33    1.952494   2.650676   0.0947768
34    2.037009   2.755511   0.0940039
35    2.104579   2.838967   0.0938559
36    2.203673   2.960582   0.0929982
37    2.340134   3.127795   0.0929690
38    2.389886   3.188895   0.0927815
39    2.532340   3.360822   0.0924736
40    2.638566   3.488184   0.0924552
41    2.723967   3.590151   0.0915913
42    2.798814   3.678576   0.0913701
43    2.933041   3.836217   0.0913701
44    3.038764   3.960172   0.0913701
45    3.134063   4.072570   0.0911907
46    3.216401   4.169142   0.0911907
47    3.306758   4.275196   0.0911849
48    3.394119   4.377700   0.0910255
49    3.516836   4.520827   0.0909013
50    3.606135   4.624368   0.0908667
51    3.738595   4.778277   0.0908667
52    3.933341   5.004355   0.0897206
53    3.994788   5.075592   0.0897206
54    4.064730   5.155600   0.0897206
55    4.198471   5.310702   0.0891292
56    4.332624   5.465521   0.0891292
57    4.427333   5.575531   0.0891292
58    4.571401   5.742082   0.0882642
59    4.676421   5.863853   0.0881232
60    4.874619   6.095600   0.0873203
61    4.990245   6.230861   0.0873203
62    5.057505   6.307430   0.0873203
63    5.166072   6.432313   0.0873091
64    5.259164   6.539470   0.0872987
65    5.496320   6.811146   0.0869827
66    5.612931   6.943444   0.0869827
67    5.794484   7.152358   0.0866042
68    5.880936   7.250295   0.0866042
69    5.973933   7.356186   0.0866042
70    6.106800   7.506923   0.0866042
71    6.227576   7.643983   0.0866042
72    6.344908   7.778277   0.0866042
73    6.459024   7.908667   0.0866042
74    6.582570   8.049466   0.0866042
75    6.713032   8.197887   0.0866042
76    6.820925   8.321356   0.0866042
77    6.927313   8.443173   0.0866042
}\misfitlxiv

\pgfplotsset{misfitplot/.style={
    xmin=0, ymin=0.08, ymax=0.132,
    xlabel={C++ time [h]},
    ylabel={best misfit},
    yticklabel style={/pgf/number format/fixed, /pgf/number format/precision=3},
    grid=major,
    legend pos=north east, legend cell align=left,
}}

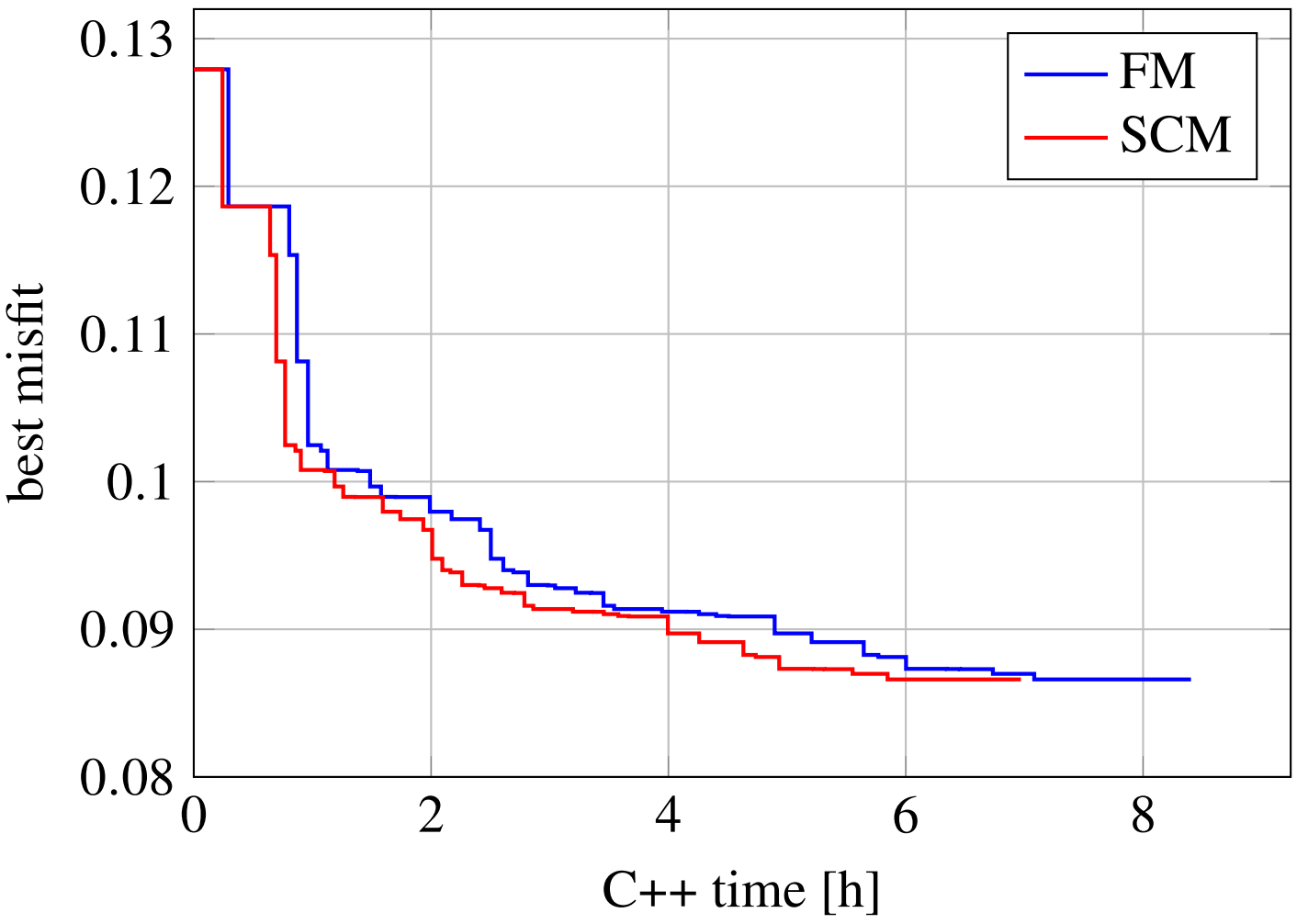
\begin{figure}[H]
\centering
\begin{tikzpicture}
\begin{axis}[misfitplot, width=0.6\linewidth, height=0.45\linewidth]
\addplot[const plot, thick, blue] table[x=tFM, y=misfit] {\misfitxvi};
\addlegendentry{FM}
\addplot[const plot, thick, red] table[x=tSCM, y=misfit] {\misfitxvi};
\addlegendentry{SCM}
\end{axis}
\end{tikzpicture}
\caption{Best misfit of the inversion on the Farum field data as a function of the cumulative C++ time, with the FM and the SCM ($200\times 200$ grid, $16$ threads).}\label{fig:misfit-T16}
\end{figure}

Figure~\ref{fig:misfit-T16} shows the results for $16$ threads. The two curves have the same shape, but the SCM curve is shorter. The C++ part takes $7.0\,\mathrm{h}$ with the SCM and $8.4\,\mathrm{h}$ with the FM. The gain factor is $1.21$.

\begin{figure}[H]
\centering
\begin{subfigure}{0.48\linewidth}
\centering
\begin{tikzpicture}
\begin{axis}[misfitplot, width=\linewidth, height=0.75\linewidth, legend style={font=\scriptsize}, label style={font=\small}, tick label style={font=\scriptsize}]
\addplot[const plot, thick, blue] table[x=tFM, y=misfit] {\misfitiv};
\addlegendentry{FM}
\addplot[const plot, thick, red] table[x=tSCM, y=misfit] {\misfitiv};
\addlegendentry{SCM}
\end{axis}
\end{tikzpicture}
\caption{$4$ threads.}
\end{subfigure}
\hfill
\begin{subfigure}{0.48\linewidth}
\centering
\begin{tikzpicture}
\begin{axis}[misfitplot, width=\linewidth, height=0.75\linewidth, ylabel={}, legend style={font=\scriptsize}, label style={font=\small}, tick label style={font=\scriptsize}]
\addplot[const plot, thick, blue] table[x=tFM, y=misfit] {\misfitviii};
\addlegendentry{FM}
\addplot[const plot, thick, red] table[x=tSCM, y=misfit] {\misfitviii};
\addlegendentry{SCM}
\end{axis}
\end{tikzpicture}
\caption{$8$ threads.}
\end{subfigure}
\par\medskip
\begin{subfigure}{0.48\linewidth}
\centering
\begin{tikzpicture}
\begin{axis}[misfitplot, width=\linewidth, height=0.75\linewidth, legend style={font=\scriptsize}, label style={font=\small}, tick label style={font=\scriptsize}]
\addplot[const plot, thick, blue] table[x=tFM, y=misfit] {\misfitxxxii};
\addlegendentry{FM}
\addplot[const plot, thick, red] table[x=tSCM, y=misfit] {\misfitxxxii};
\addlegendentry{SCM}
\end{axis}
\end{tikzpicture}
\caption{$32$ threads.}
\end{subfigure}
\hfill
\begin{subfigure}{0.48\linewidth}
\centering
\begin{tikzpicture}
\begin{axis}[misfitplot, width=\linewidth, height=0.75\linewidth, ylabel={}, legend style={font=\scriptsize}, label style={font=\small}, tick label style={font=\scriptsize}]
\addplot[const plot, thick, blue] table[x=tFM, y=misfit] {\misfitlxiv};
\addlegendentry{FM}
\addplot[const plot, thick, red] table[x=tSCM, y=misfit] {\misfitlxiv};
\addlegendentry{SCM}
\end{axis}
\end{tikzpicture}
\caption{$64$ threads.}
\end{subfigure}
\caption{Best misfit of the inversion as a function of the cumulative C++ time, with the FM and the SCM, for different numbers of threads ($200\times 200$ grid). The time scale is different in each plot.}\label{fig:misfit-threads}
\end{figure}
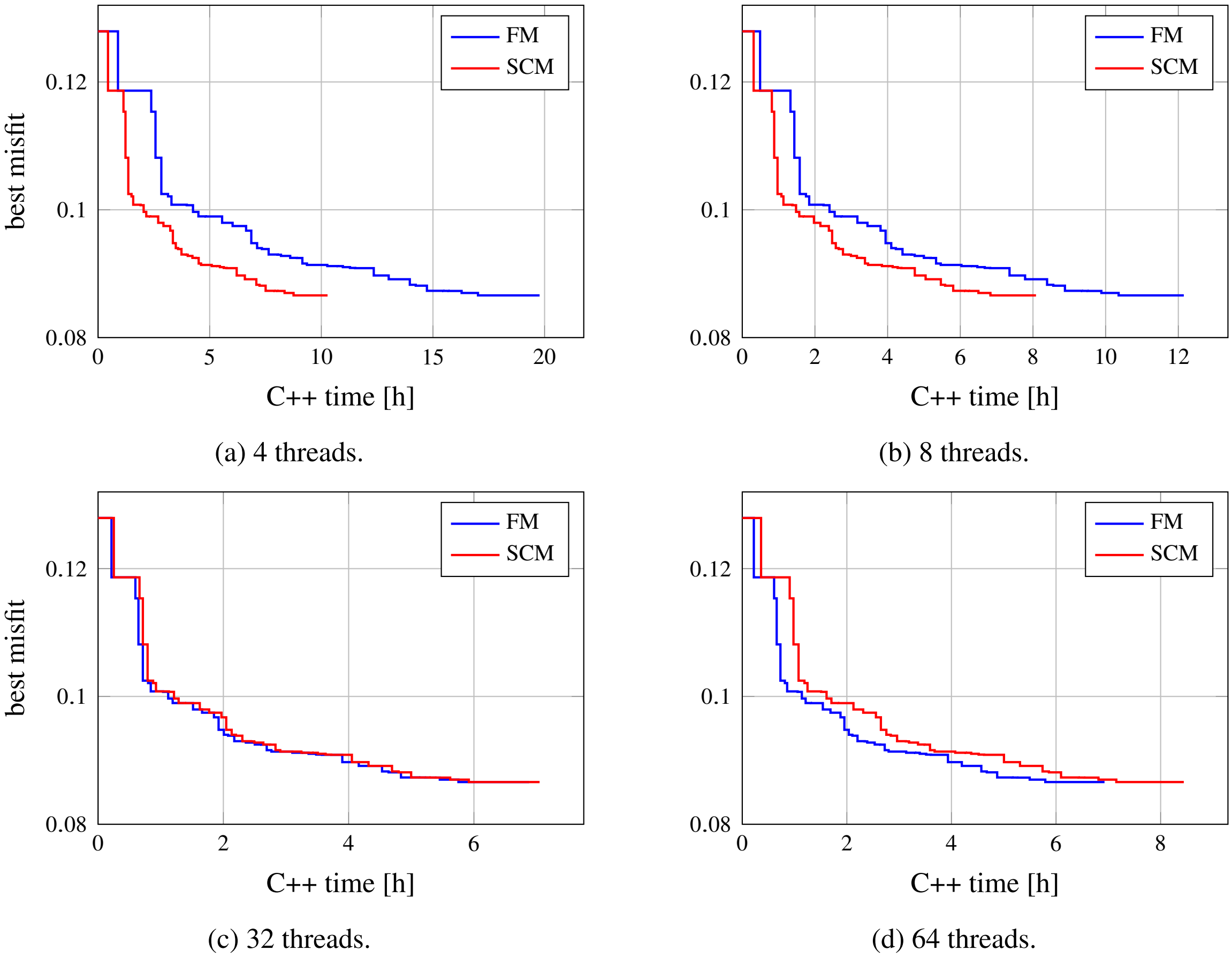

This gain is smaller than the speed-up of the forward model alone in Section~\ref{sec:forward-results}, where $14$ threads were used on a laptop. The reason is the parallelization. It is an important factor in the comparison of the two methods, and it favours the FM. In the FM, each source is independent: the assembly, the factorization and the solution of the full systems are all done in parallel. In the SCM, the factorization of $A_{\mathrm{ii}}(\omega)$ and the Schur complement $S(\omega)$ are shared by all the sources. They are computed once for each wavenumber, before the parallel loop. So a larger part of the SCM is serial, and this part does not get faster with more threads. To show this, Figure~\ref{fig:misfit-threads} gives the same inversion with $4$, $8$, $32$ and $64$ threads.

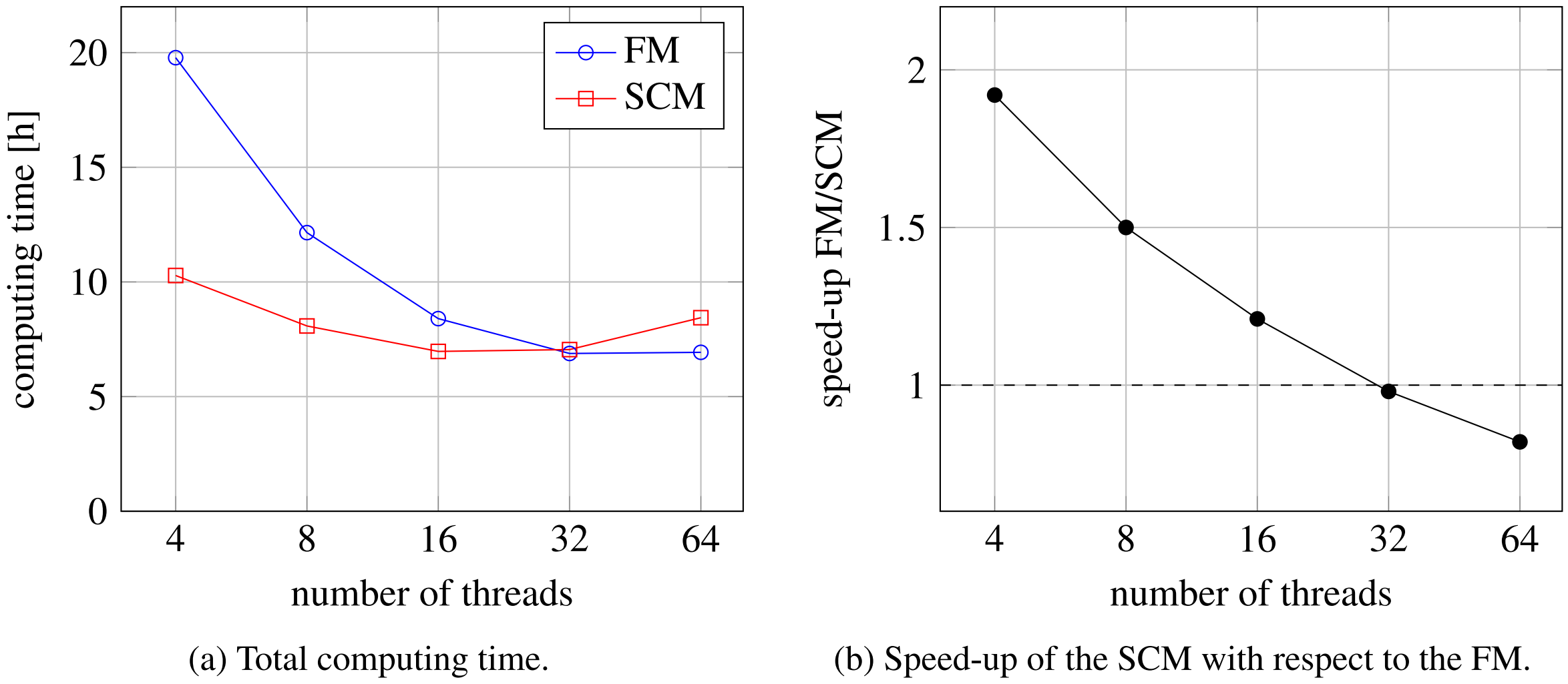
\begin{figure}[H]
\centering
\begin{subfigure}{0.49\linewidth}
\centering
\begin{tikzpicture}
\begin{semilogxaxis}[
    width=\linewidth, height=0.85\linewidth,
    log basis x=2,
    xtick={4,8,16,32,64}, xticklabels={4,8,16,32,64},
    xlabel={number of threads}, ylabel={computing time [h]},
    xmin=3, xmax=80, ymin=0, ymax=22,
    legend pos=north east, legend cell align=left,
    grid=major,
]
\addplot[blue, mark=o] coordinates {(4,19.78) (8,12.15) (16,8.40) (32,6.88) (64,6.93)};
\addlegendentry{FM}
\addplot[red, mark=square] coordinates {(4,10.28) (8,8.08) (16,6.97) (32,7.05) (64,8.44)};
\addlegendentry{SCM}
\end{semilogxaxis}
\end{tikzpicture}
\caption{Total computing time.}
\end{subfigure}
\hfill
\begin{subfigure}{0.49\linewidth}
\centering
\begin{tikzpicture}
\begin{semilogxaxis}[
    width=\linewidth, height=0.85\linewidth,
    log basis x=2,
    xtick={4,8,16,32,64}, xticklabels={4,8,16,32,64},
    xlabel={number of threads}, ylabel={speed-up FM/SCM},
    xmin=3, xmax=80, ymin=0.6, ymax=2.2,
    grid=major,
]
\addplot[black, dashed, thin, forget plot] coordinates {(3,1) (80,1)};
\addplot[black, mark=*] coordinates {(4,1.92) (8,1.50) (16,1.21) (32,0.98) (64,0.82)};
\end{semilogxaxis}
\end{tikzpicture}
\caption{Speed-up of the SCM with respect to the FM.}
\end{subfigure}
\caption{Total computing time of the inversion and speed-up as a function of the number of threads, with the FM and the SCM (field data, $200\times 200$ grid, $N_s=128$).}\label{fig:time-threads}
\end{figure}

With few threads, the SCM is much faster. When we add threads, the time of the FM decreases much faster than the time of the SCM, because the serial part of the SCM becomes dominant.

Too many threads is also bad for both methods. The SCM is fastest with $16$ threads and the FM is fastest with $32$ threads. With $N_s=128$ sources and many threads, each thread only has a few sources to process, and the cost of the parallelization is no longer compensated. The work per source is much smaller in the SCM, so the SCM is affected first.

To conclude, the SCM is most useful when the resources are limited, i.e., when only a few threads are available on the cluster for each inversion. For example, the uncertainty of a deterministic inversion can be studied by running several inversions from different initial guesses, each on a small group of threads. Similarly, stochastic inversion methods run many chains in parallel, each with only a few threads.


\section{Conclusion}\label{sec:conclusion}

In the DDP-2.5D model, the Robin boundary conditions depend on the position of the source. So the matrix of the linear system changes with the source, and the full method (FM) assembles and factorizes $N_\omega\times N_s$ full matrices for each fracture network. We have proposed a static condensation method (SCM), which uses the fact that the source only changes the equations of the boundary cells. For each wavenumber, the SCM factorizes the interior block once and computes the Schur complement on the boundary unknowns. Then, for each source, it only solves a small dense system and reconstructs the interior unknowns. The method is exact in the following sense: it gives the same potentials as the FM and it does not change the physical model.

The numerical results show that the SCM is faster than the FM for all the grids we tested, with a speed-up between $1.69$ and $3.34$ for $128$ sources. The speed-up grows with the resolution, because the SCM scales better with the number of cells. It also grows with the number of sources: the SCM becomes faster than the FM for about $37$ sources, and the speed-up reaches $3.40$ for $500$ sources on the $200\times 200$ grid. The gain decreases when the fracture network is denser, from about $2$ for a few fractures to $1.16$ for $100$ fractures, because the geometric processing of the fractures and the assembly cost the same for the two methods; on the solving part alone, the speed-up grows from $1.7$ to $3.4$. The price of the SCM is memory: it uses $2.2$ to $3.1$ times more memory than the FM, which limits the size of the grids that can be handled with a direct solver. In the inversion code MontpInv applied to the Farum field data, the two methods give the same results, and only the computing time changes. With $16$ threads, the SCM reduces the time of the forward solver from $8.4\,\mathrm{h}$ to $7.0\,\mathrm{h}$, i.e.,\ a gain of $1.21$. This gain depends strongly on the number of threads, because the factorization of $A_{\mathrm{ii}}(\omega)$ and the Schur complement are computed outside the parallel loop: it is about $1.9$ with $4$ threads and $1.5$ with $8$ threads, but the FM becomes faster with $32$ threads or more. The SCM is therefore most useful when only a few threads are available for each inversion chain, which is the usual case when many chains run at the same time.

The SCM is not limited to the finite volume scheme used in this work. The method presented in Section~\ref{sec:static-condensation} only uses a property of the discrete system: the dependence on the source is confined to the block $A_{\mathrm{bb}}$ of the boundary unknowns. This property comes from the nature of the Robin condition, which is a local condition on the boundary, and not from the finite volume scheme. The discrete scheme can be improved by increasing the degree of function used in the approximation and still keeping a structure adapted to the SCM. The same argument also holds in three dimensions, where the number of boundary unknowns grows like the square of the grid size, while the total number of unknowns grows like its cube. The gap between the size of the reduced systems and the size of the full systems is then larger than in 2D, but the memory needed to compute the dense Schur complement grows too, and should be studied in this case.


\section*{Acknowledgments}
This work has been realized with the support of MESO@LR-Platform at the University of Montpellier.

\section*{Data Availability Statement}
The code used in this study is available on Zenodo at \url{https://doi.org/10.5281/zenodo.25246102} and on GitHub at \url{https://github.com/BaptisteCV/ERT_DDP2.5D-FWD/}. 

\section*{Declaration of generative AI and AI-assisted technologies in the manuscript preparation process}
During the preparation of this work the authors used Claude Opus 5.5 to assist with translation and with the creation of TikZ figures. After using this tool, the authors reviewed and edited the content as needed and take full responsibility for the content of the published article.
\printbibliography
\appendix
\section{Coefficients of the discrete equations}\label{app:coefficients}
The appendix gives the expressions of the exchange coefficient and the coefficients of the node equations \eqref{eq:node-equation} and of the cell equations \eqref{eq:modified-FVM}, following \cite{Roubinet2014}.

\subsection{Fracture--matrix exchange coefficient}\label{app:alpha}

All the fractures contained in a cell $V_{I,J}$ share the same exchange coefficient: $\alpha^k=\alpha^{I,J}$ for $k\in\mathcal{S}_{I,J}$, with \cite{Roubinet2014,LiLee2008}
\begin{equation*}
\alpha^{I,J}=\frac{\min\big(\sigma_m^{I,J},\bar{\sigma}_f^{I,J}\big)}{\langle d\rangle_{I,J}},
\qquad
\bar{\sigma}_f^{I,J}=\frac{1}{\Lambda_{I,J}}\sum_{k\in\mathcal{S}_{I,J}}\sigma_f^kL_k,
\qquad
\Lambda_{I,J}=\sum_{k\in\mathcal{S}_{I,J}}L_k,
\end{equation*}
where $\bar{\sigma}_f^{I,J}$ is the length-weighted mean conductivity of the fractures of the cell, and $\langle d\rangle_{I,J}$ is the average normal distance between these fractures and the points of the cell. For a point of abscissa $x_k$ on the fracture $k$, let $d_1(x_k)$ and $d_2(x_k)$ be the distances from this point to the boundary $B_{I,J}$ of the cell, along the normal to the fracture, on each side of the fracture. The mean distance to the fracture of the points of this normal segment is $(d_1^2+d_2^2)/(2(d_1+d_2))$, and
\begin{equation*}
\langle d\rangle_{I,J}=\frac{1}{\Lambda_{I,J}}\sum_{k\in\mathcal{S}_{I,J}}\int_0^{L_k}\frac{d_1(x_k)^2+d_2(x_k)^2}{2\big(d_1(x_k)+d_2(x_k)\big)}\,dx_k.
\end{equation*}
In practice, this integral is computed with the midpoint rule on $100$ sub-segments of each fracture. When the cell contains no fracture, $\alpha^{I,J}=0$.

\subsection{Analytical solution along a fracture}\label{app:phi_f}

For a fracture $k$ contained in $V_{I,J}$, we define
\begin{equation*}
\lambda_k=\sqrt{\omega^2+\frac{\alpha^k}{e_f^k\sigma_f^k}},
\qquad
\beta_k=\frac{\alpha^k}{e_f^k\sigma_f^k\,\lambda_k^2}\in(0,1).
\end{equation*}
With $\phi_m=\varphi_m^{I,J}$ constant along the fracture, \eqref{eq:fracture-ode} reads $d^2\phi_f^k/dx_k^2=\lambda_k^2\big(\phi_f^k-\beta_k\varphi_m^{I,J}\big)$, whose solution with endpoint values $\varphi_f^{i_k}$ and $\varphi_f^{j_k}$ is \eqref{eq:phi_f} with
\begin{equation}\label{eq:C-functions}
C^{i_k}(x_k)=\frac{\sinh\big(\lambda_k(L_k-x_k)\big)}{\sinh(\lambda_kL_k)},
\quad
C^{j_k}(x_k)=\frac{\sinh(\lambda_kx_k)}{\sinh(\lambda_kL_k)},
\quad
C^{(I,J)}(x_k)=\beta_k\big(1-C^{i_k}(x_k)-C^{j_k}(x_k)\big).
\end{equation}

\subsection{Coefficients of the node equations}\label{app:nodes}

Differentiating \eqref{eq:phi_f} with \eqref{eq:C-functions} gives, for a fracture $k\in\mathcal{S}_i$ whose other extremity is denoted by $i'$ ($i'=j_k$ if $i=i_k$, and $i'=i_k$ if $i=j_k$),
\begin{equation}\label{eq:derivative-node}
\partial_i\phi_f^k=-\frac{\lambda_k}{\tanh(\lambda_kL_k)}\,\varphi_f^i+\frac{\lambda_k}{\sinh(\lambda_kL_k)}\,\varphi_f^{i'}+\beta_k\lambda_k\tanh\Big(\frac{\lambda_kL_k}{2}\Big)\,\varphi_m^{V(k)},
\end{equation}
the expression being the same at both extremities by symmetry. Plugging \eqref{eq:derivative-node} into \eqref{eq:kirchhoff} gives the coefficients of \eqref{eq:node-equation}:
\begin{equation*}
P_i=\omega^2\bar{\sigma}_i\bar{e}_i^2+\sum_{k\in\mathcal{S}_i}\frac{\sigma_f^ke_f^k\,\lambda_k}{\tanh(\lambda_kL_k)},
\qquad
T_k=\frac{\sigma_f^ke_f^k\,\lambda_k}{\sinh(\lambda_kL_k)},
\qquad
Q_k=\frac{\alpha^k}{\lambda_k}\tanh\Big(\frac{\lambda_kL_k}{2}\Big),
\end{equation*}
where we used $\sigma_f^ke_f^k\beta_k\lambda_k=\alpha^k/\lambda_k$.

\subsection{Coefficients of the cell equations}\label{app:cells}
\subsubsection{Exchange term.}\label{app:cells:exchange}

Integrating \eqref{eq:C-functions} along the fracture gives
\begin{equation*}
\int_0^{L_k}C^{i_k}\,dx_k=\int_0^{L_k}C^{j_k}\,dx_k=\frac{1}{\lambda_k}\tanh\Big(\frac{\lambda_kL_k}{2}\Big),
\qquad
\int_0^{L_k}C^{(I,J)}\,dx_k=\beta_k\Big(L_k-\frac{2}{\lambda_k}\tanh\Big(\frac{\lambda_kL_k}{2}\Big)\Big),
\end{equation*}
so that the exchange term $\int_0^{L_k}\alpha^k\big(\varphi_m^{I,J}-\phi_f^k(x_k)\big)\,dx_k$ of \eqref{eq:FVM} equals $M_k\varphi_m^{I,J}+F_k\varphi_f^{i_k}+G_k\varphi_f^{j_k}$\DR{\sout{,}} with
\begin{equation*}
M_k=\alpha^k\Big((1-\beta_k)L_k+\frac{2\beta_k}{\lambda_k}\tanh\Big(\frac{\lambda_kL_k}{2}\Big)\Big) \qquad \mbox{and}
\qquad
F_k=G_k=-\frac{\alpha^k}{\lambda_k}\tanh\Big(\frac{\lambda_kL_k}{2}\Big).
\end{equation*}

\subsubsection{Interior faces.}\label{app:cells:interior}

For a face $F_d$ shared with a neighbouring cell of conductivity $\sigma_m^{(d)}$, the coefficient of the two-point flux approximation \eqref{eq:flux-approx} uses the harmonic mean of the conductivities of the two cells:
\begin{equation*}
\sigma_m^d=\frac{2\,\sigma_m^{I,J}\sigma_m^{(d)}}{\sigma_m^{I,J}+\sigma_m^{(d)}}\,\frac{\ell_d}{\Delta_d}.
\end{equation*}


\end{document}